\documentclass[a4paper,12pt]{article}
\usepackage[utf8]{inputenc}
\usepackage[top=0.7in, bottom=1.43in, left=1in, right=1in]{geometry}
\usepackage{amsmath, amssymb, amsthm}
\usepackage{mathrsfs}
\usepackage{enumerate}
\usepackage{hyperref}
\usepackage{color} 
\usepackage{float}
\usepackage{xcolor, soul}
\usepackage{tikz}
\usetikzlibrary{arrows.meta, positioning}
\usepackage{parskip}
\usepackage{graphicx}

 \newcommand{\N}{\mathbb{N}}
\newcommand{\Z}{\mathbb{Z}}

\newcommand{\bx}{\boldsymbol{x}}
\newcommand{\by}{\boldsymbol{y}}

\newcommand{\Fix}{\operatorname{Fix}}
\newcommand{\Per}{\operatorname{Per}}

\newcommand{\diam}{\operatorname{diam}}

\newcommand{\F}{\mathcal F}
\newcommand{\E}{\mathcal E}

\newtheorem{definition}{Definition}[section]
\newtheorem{proposition}{Proposition}[section]
\newtheorem{corollary}[proposition]{Corollary}
\newtheorem{theorem}[proposition]{Theorem}
\newtheorem{lemma}[proposition]{Lemma}
\newtheorem{remark}[proposition]{Remark}
\newtheorem{example}[proposition]{Example}

\theoremstyle{definition}

\numberwithin{equation}{section}

\title{{\bf Mean Asymptotic and Mean Proximal Expansive Amenable Group Actions}} 
\author{Manoj B. Prajapati$^a$, Pramod Kumar Das$^{b,*}$\\ 
\footnotesize $^a$ Department of Mathematical Sciences, P. D. Patel Institute of Applied Sciences,\\ 
\footnotesize Charotar University of Science and Technology (CHARUSAT),\\ \footnotesize Changa, Anand 388421, India.\\
\footnotesize $^b$ Department of Mathematics and Statistics, School of Science,\\
\footnotesize Gandhi Institute of Technology and Management (Deemed to be University),\\
\footnotesize Doddaballapur Taluk, Bengaluru, Karnataka 561203, India\\
\footnotesize pramod.math.ju@gmail.com; manoj.prajapati.2519@gmail.com}  
\date{}

\begin{document}
\maketitle

\begin{abstract}
\noindent We study asymptotic expansivity for actions of countably infinite discrete groups and extend mean asymptotic expansivity to actions of countably infinite discrete amenable groups on compact metric spaces. We also introduce mean proximal expansivity for such actions. Using an invariant-measure characterization, we prove that mean asymptotic expansivity is independent of the choice of the F{\o}lner sequence. In contrast, mean proximal expansivity may depend on the F{\o}lner sequence. However, these two properties are equivalent along tempered F{\o}lner sequences. We construct examples which distinguish these three variants of expansivity from each other. We also construct examples to distinguish mean asymptotic and mean proximal expansive systems from mean asymptotic and mean proximal systems, respectively. We prove that a mean proximally expansive action of a finitely generated amenable group has at most countably many periodic points. Such a distal action forces the phase space to be finite and we show by an example that the assumption of finite generation cannot be omitted in general. For equicontinuous action, the same conclusion holds even if the group is not finitely generated. Finally, we investigate the behavior of these three variants of expansivity under topological conjugacy, finite products, and restrictions to finite-index subgroups. 

\mbox{}
\medskip

\mbox{}   
\end{abstract} 

------------------------------

$^*$Corresponding author 

E-mail address: pramod.math.ju@gmail.com (P. K. Das)

\section{Introduction} 

In topological dynamics, one of the most extensively studied notions for homeomorphisms is known as expansivity (see \cite{AH}). In \cite{B,BDS}, the authors studied this notion for group actions on compact metric spaces. In \cite{LSXX}, the authors proved that a finitely generated group with subexponential growth cannot act expansively on a nondegenerate Suslinian continuum. In \cite{LSXXarXiv}, the authors constructed a distal and expansive action of an infinitely generated group on an infinite compact metric space. In \cite{CL2018, DD}, the authors explored the usefulness of expansivity in understanding stability of finitely generated group actions. In \cite{CL,M,ST}, the authors considered the algebraic study of expansive group actions. One of the purposes of this paper is to introduce and study a variant of expansivity known as asymptotic expansivity for countably infinite discrete group actions on compact metric spaces.

In the study of dynamical systems, the asymptotic behavior of pairs of orbits leads to several fundamental notions, including asymptotic pairs, proximal pairs, mean asymptotic pairs, and mean proximal pairs, as well as the corresponding classes of dynamical systems. These concepts provide a framework for analyzing the long-term behavior and the extent to which two orbits approach or separate from each other. 

In \cite{RJ}, the authors studied asymptotic systems generated by continuous maps, in which every pair of orbits is asymptotic. They also studied mean asymptotic systems, in which every pair of orbits is mean asymptotic. 
In \cite{LMV}, the authors introduced asymptotically expansive systems generated by continuous maps, in which every pair of orbits that remains uniformly close throughout forward time is asymptotic. Moreover, in \cite{N}, the author introduced similar systems called limit expansive systems generated by homeomorphisms, in which every pair of orbits staying close for all time in past as well as in future by a predefined distance is asymptotic in past as well as in future. Further, in \cite{DB,DP}, the authors introduced and studied mean asymptotically expansive systems generated by continuous maps, in which any pair of orbits staying close for all time in future by a predefined distance is mean asymptotic. Furthermore, in \cite{OW}, the authors introduced mean proximal pairs and studied mean distal systems generated by homeomorphisms. Following them, the authors of \cite{DL} introduced forward mean proximal pairs and forward mean proximal systems generated by continuous maps. In \cite{RJ}, the authors investigated these systems under the name of mean proximal systems and proved that they coincide with mean asymptotic systems.   

In \cite{YZ}, the authors proved this equivalence between $\mathcal{F}$-mean asymptotic systems and $\mathcal{F}$-mean proximal systems for actions of countably infinite discrete amenable groups on compact metric spaces, where the F{\o}lner sequence $\mathcal{F}$ is assumed to be tempered. 
This result is particularly useful because every countably infinite discrete amenable group admits a tempered F{\o}lner sequence (see \cite[Proposition 1.4]{L}). 

In this paper, we study asymptotically expansive systems, mean asymptotically expansive systems and $\mathcal{F}$-mean proximally expansive systems for countably infinite discrete amenable group actions. We show that $\mathcal{F}$-mean asymptotic expansivity is independent of the choice of the F{\o}lner sequence  (see Theorem \ref{folner-independence}) but $\mathcal{F}$-mean proximal expansivity is not (see Example \ref{MPE-but-not-MAE}). Further, we prove that these two notions are equivalent along tempered F{\o}lner sequences (see Theorem \ref{Tempered-MPE-iff-MAE}). We construct an asymptotically expansive group action which is not expansive (see Example \ref{AsympExpbutnotExp}), a mean asymptotically expansive group action which is not asymptotically expansive (see Example \ref{MAE-but-not-AE}) and an $\mathcal{F}$-mean proximally expansive group action which is not mean asymptotically expansive (see Example \ref{MPE-but-not-MAE}). We also construct examples to show that mean asymptotically expansive systems and $\mathcal{F}$-mean proximally expansive systems are weaker than mean asymptotic systems and $\mathcal{F}$-mean proximal systems (see Example \ref{MAE-not-MA}), respectively. Furthermore, Example \ref{MPE-but-not-MAE} shows that the equivalence between mean asymptotic systems and $\mathcal{F}$-mean proximal systems may not hold unless the F{\o}lner sequence $\mathcal{F}$ is tempered. 

Further, we establish that the introduced notions are invariant under topological conjugacy (see Proposition \ref{conjugacy-invariance}). As a consequence, these notions are independent of the choice of a compatible metric on the compact metrizable space (see Corollary \ref{metric-independence}). Furthermore, we show that the diagonal action on a finite product space, equipped with the maximum metric, is asymptotically expansive (resp. mean asymptotically expansive) if and only if each of the individual actions possesses the corresponding property (see Proposition \ref{finite-products}). We also establish a related partial result for \(\mathcal{F}\)-mean proximally expansive group actions (see Proposition \ref{Product}). Moreover, we prove that a group action is asymptotically expansive (resp. mean asymptotically expansive) if and only if the action restricted to a finite-index subgroup has the corresponding property (see Proposition \ref{finite-index}). A similar partial result is obtained for \(\mathcal{F}\)-mean proximally expansive group actions (see Proposition \ref{Prox-finite-index}). Finally, we construct an example demonstrating that the finite-index assumption is necessary.

Furthermore, we prove that an $\mathcal{F}$-mean proximally expansive action of a finitely generated discrete amenable group has at most countably many periodic points (see Theorem \ref{MP-implies-P}). If, in addition, such an action is distal, then the phase space must be finite (see Corollary \ref{distal-finite}). We use the distal expansive action constructed in \cite[Example 3.8]{{LSXXarXiv}} to show that the finite-generation assumption in Corollary \ref{distal-finite} cannot be dropped. We also prove that if an $\mathcal{F}$-mean proximally expansive action of an arbitrary infinite discrete amenable group is equicontinuous, then the phase space must be finite (see Corollary \ref{equicontinuous-finite}).       

\section{Definitions and Preliminaries} 

Throughout this paper, $(X,d)$ (or simply $X$) denotes a nonempty compact metric space and $G$ denotes a countably infinite discrete group. The group $G$ is assumed to be acting continuously on $X$, i.e. each map $x\mapsto gx$ is a homeomorphism whose inverse is $x\mapsto g^{-1}x$. We denote such an action of $G$ on $X$ by the tuple $(X,G)$. 

\noindent The set $K=\{g\in G : gx=x \text{ for all }x\in X\}$ is called the Kernel of the group action $(X,G)$. Further, $(X,G)$ is called faithful if the identity is the only group element that fixes every point of $X$, equivalently, $\{g\in G : gx=x \text{ for all }x\in X\}=\{e\}$,
where $e$ denotes the identity element of $G$.

\noindent The diameter of $X$ is denoted and defined by $\diam(X)=\sup\lbrace d(x,y):x,y\in X\rbrace$. The cardinality of a set $A$ is denoted by $|A|$. The set $A\triangle B$ denotes the symmetric difference of the sets $A$ and $B$. We use $H\leq G$ to denote that $H$ is a subgroup of $G$ and $[G:H]$ to denote the index of $H$ in $G$.

\noindent We define the orbit of $x$ under the action $(X,G)$ by $Gx=\lbrace gx:g\in G \rbrace$. The set of all fixed points and periodic points of $(X,G)$ are respectively defined by 
\[Fix(X,G)=\lbrace x\in X:gx=x \textit{ for all } g\in G\rbrace \textit{ and } Per(X,G)=\lbrace x\in X:|Gx| \textit{ is finite}\rbrace.\]      
\noindent The actions $(X,G)$ and $(Y,G)$ are called topologically conjugate if there exists a homeomorphism $\phi:X\to Y$ such that $g\phi(x)=\phi(gx)$ for all $x\in X$ and $g\in G$. 

\noindent Let $\Delta_X=\lbrace (x,x):x\in X\rbrace$ denote the diagonal in $X\times X$. For $\delta>0$, we define \[\Gamma_{\delta}^G(x)=\lbrace y\in X:d(gx,gy)\leq \delta \text{ for all } g\in G \rbrace\]  
\[R_{\delta}^{(X,G)}=\lbrace (x,y)\in X\times X:d(gx,gy)\leq \delta \text{ for all } g\in G \rbrace.\] 
\begin{definition} 
The action $(X,G)$ is said to be
\begin{itemize}
\item [(a)] expansive (see \cite{BDS}) if there exists $\delta>0$ such that $(x,y)\in R_{\delta}^{(X,G)}$ implies that $(x,y)\in \Delta_X$, i.e. $x=y$. Such constant $\delta$ is called an expansivity constant.  
\item [(b)] distal if for every pair of distinct points
$x,y\in X$, we have $\inf\limits_{g\in G}d(gx,gy)>0$. 
\item [(c)] equicontinuous if the family of homeomorphisms $\{g:X\to X\}_{g\in G}$ is equicontinuous.  
\end{itemize}    
\end{definition}

\noindent Let us denote the set of all Borel sets in $X$ by $\mathcal{B}(X)$ and the set of all Borel probability measures on $X$ by $\mathcal{M}(X)$. A measure $\mu\in\mathcal{M}(X)$ is said to be $G$-invariant if 
\[\mu(g B)=\mu(B) \text{ for all } g\in G \text{ and } B\in \mathcal{B}(X).\] 

\noindent The weak-$*$ topology on $\mathcal{M}(X)$ is defined by the convergence $\mu_n\rightarrow\mu$ if and only if $\int \phi d\mu_n\rightarrow\int \phi d\mu$ for every continuous map $\phi:X\rightarrow \mathbb{R}$ if and only if $\limsup\limits_{n\to \infty} \mu_n(F)\leq \mu(F)$ for all closed sets $F$ in $X$ (see \cite[Theorem 2.1]{B1968}). 

\noindent In addition, if $G$ is an amenable group, then
$\mathcal{F}=\{F_n\}_{n\in\mathbb{N}}$ denotes a F{\o}lner sequence in $G$, i.e. each $F_n$ is a nonempty finite subset of $G$ such that
\[
\lim_{n\to\infty}
\frac{|gF_n\triangle F_n|}{|F_n|}
=
0
\quad
\text{for all }g\in G. 
\] 
\noindent A F{\o}lner sequence $\mathcal{F}=\{F_n\}_{n\in\mathbb{N}}$ is said to be tempered if there exists a real constant $C>0$ such that 
\[\left|\bigcup\limits_{k=1}^n F_k^{-1}F_{n+1}\right|\leq C|F_{n+1}| \text{ for all } n\in\mathbb{N}.\] 
The group $G$ is called finitely generated if $G$ has some finite generating set $S$ so that every element of $G$ can be written as the combination (under the group operation) of finitely many elements of $S$ and of inverses of these elements. 
\smallskip 

We recall two results on mean asymptoticity and mean proximality that will be used later.
The second result is an extension of the first one to amenable group actions. 
\smallskip

\begin{definition}
(see \cite{RJ})
Let $T:X\rightarrow X$ be a continuous map. A pair $(x,y)\in X\times X$ is said to be a mean asymptotic pair (resp. mean proximal pair) if \[\lim\limits_{n\to\infty} \frac{1}{n}\sum\limits_{i=0}^{n-1} d(T^i(x),T^i(y))=0\quad \left(\text{resp. } \liminf\limits_{n\to\infty} \frac{1}{n}\sum\limits_{i=0}^{n-1} d(T^i(x),T^i(y))=0\right).\]  
The system $(X,T)$ is said to be mean asymptotic (resp. mean proximal) if every pair is mean asymptotic (resp. mean proximal).  
\end{definition}  
\smallskip

\begin{theorem}
(\cite[Theorem 1.2]{RJ})
Let $T:X\rightarrow X$ be a continuous map. Then, the following are equivalent: 
\begin{itemize}
\item [(1)] $(X,T)$ is mean proximal.
\item [(2)] $(X,T)$ is mean asymptotic.
\item [(3)] Every measure $\lambda\in M(X\times X,T\times T)$ satisfies $\lambda(\Delta_X)=1$.   
\item [(4)] $(X,T)$ is uniquely ergodic and the unique measure of $M(X,T)$ is a delta measure $\delta_{x_0}$ on a fixed point $x_0$ (the unique fixed point).
\item [(5)] $(X\times X,T\times T)$ is mean proximal.
\end{itemize}     
\end{theorem} 
\smallskip

\begin{definition}
(see \cite{YZ})
Let $G$ be a countably infinite discrete amenable group and let $\mathcal{F}=\{F_n\}_{n=1}^{\infty}$ be a F{\o}lner sequence of $G$. A pair $(x,y)\in X\times X$ is called $\mathcal{F}$-mean asymptotic pair (resp. $\mathcal{F}$-mean proximal pair) if \[\lim\limits_{n\to\infty} \frac{1}{|F_n|}\sum\limits_{g\in F_n} d(gx,gy)=0\quad \left(\text{resp. } \liminf\limits_{n\to\infty} \frac{1}{|F_n|}\sum\limits_{g\in F_n} d(gx,gy)=0\right).\]   
The action $(X,G)$ is called $\mathcal{F}$-mean asymptotic (resp. $\mathcal{F}$-mean proximal) if every pair is $\mathcal{F}$-mean asymptotic (resp. $\mathcal{F}$-mean proximal). 
\end{definition}
\smallskip 

\begin{theorem}
\label{Main} 
(\cite[Theorem 2]{YZ})
Let $G$ be a countably infinite discrete amenable group and $\mathcal{F}=\{F_n\}_{n=1}^{\infty}$ be a tempered F{\o}lner sequence of $G$. Then, the following are equivalent: \begin{itemize}
\item [(1)] $(X,G)$ is mean proximal for $\mathcal{F}$. 
\item [(2)] $(X,G)$ is mean asymptotic for $\mathcal{F}$. 
\item [(3)] Every measure $\lambda\in M(X\times X,G)$ satisfies $\lambda(\Delta_X)=1$. 
\item [(4)] $(X,G)$ is uniquely ergodic and the unique measure of $M(X,G)$ is a Dirac measure $\delta_{x_0}$ on the unique fixed point $x_0$. 
\item [(5)] $(X\times X,G)$ is mean proximal for $\mathcal{F}$. 
\end{itemize}     
\end{theorem}

\section{Asymptotic and Mean Asymptotic Expansivity }  

\begin{definition}
A pair $(x,y)\in X\times X$ is said to be an asymptotic pair for a group action $(X,G)$ if for every $\varepsilon>0$, the set $\bigl\{g\in G:d(gx,gy)\geq\varepsilon\bigr\}$ is finite. In other words, for every $\varepsilon>0$, there exists finite subset $K_\varepsilon$ of $G$ such that $d(gx,gy)<\varepsilon$ for all $g\in {G\setminus K_\varepsilon}$. 

The action $(X,G)$ is called \emph{asymptotic} if every pair
$(x,y)\in X\times X$ is asymptotic pair.

The action $(X,G)$ is said to be asymptotically expansive if there exists $\delta>0$ such that $(x,y)\in R_{\delta}^{(X,G)}$ implies that $(x,y)$ is an asymptotic pair. Such constant $\delta$ is called an asymptotic expansivity constant.    
 \end{definition} 
\medskip

\begin{example}
\label{AsympExpbutnotExp} 
Let
$A=\{0\}\cup\left\{\frac1n:n\in\mathbb N\right\}$. 
Let $\mathbf0\in A^{\Z^2}$ be 
defined by
$\mathbf0(h)=0$ for all $h\in {\Z^2}$. For $n\in\mathbb N$
and $p\in\mathbb Z^2$, let $\bx_{n,p}\in A^{\Z^2}$ be defined by
\[
\bx_{n,p}(h)=
\begin{cases}
1/n, & h=p,\\
0,   & h\neq p.
\end{cases}
\]
Consider 
$X:=\{\mathbf{0}\}\cup
\{\bx_{n,p}:n\in\mathbb N,\ p\in\mathbb Z^2\}$. 
Equip $X$ with the metric
\[d(\bx,\by)=\frac19\sum_{h\in\mathbb Z^2}
\frac{|\bx(h)-\by(h)|}{2^{\|h\|_1}} \text{, where } \|h\|_1=\|(h_1,h_2)\|_1=|h_1|+|h_2|.\]
This metric induces the product topology on $X$. Since $A$ is compact and $X$ is closed in $A^{\mathbb Z^2}$, therefore $X$ is a compact metric space. Define an action $T$ of $\mathbb Z^2$ on $X$ by
$(T^g \bx)(h)=\bx(h+g)$ for $g,h\in\mathbb Z^2$. 
Each $T^g$ preserves $X$ and is a homeomorphism with inverse $T^{-g}$.
Moreover, $T^{g+k}=T^g\circ T^k$ for all $g,k\in\mathbb Z^2$.

We claim that $(X,\Z^2)$ is
asymptotic. For every $g\in\mathbb Z^2$,
$T^g \bx_{n,p}=\bx_{n,p-g}$ and 
$d(T^g \bx_{n,p},\mathbf{0})
=\frac{1}{9n}2^{-\|p-g\|_1}$. 
For fixed $p$ and $n$, we have $d(T^g \bx_{n,p},\mathbf{0})\to 0$ as $||g||_1\to\infty$. It follows that, for all $\bx,\by\in X$,
\[
d(T^g \bx,T^g \by)
\leq d(T^g \bx,\mathbf{0})+d(T^g \by,\mathbf{0})
\rightarrow 0
\quad\text{as }||g||_1\to\infty.
\] 
Consequently, for every $\varepsilon>0$, the set
$\{g\in\mathbb Z^2:d(T^g \bx,T^g \by)\geq\varepsilon\}$
is finite. Hence, the action is asymptotically expansive.

On the other hand, let $c>0$. Choose $n\in\mathbb N$ such that
$\frac{1}{9n}<c$. Now \[d(T^g \bx_{n,0},T^g\mathbf{0})
=\frac{1}{9n}2^{-\|g\|_1}
\leq\frac{1}{9n}<c\]
for every $g\in\mathbb Z^2$. 
Thus, the action is not expansive. 
\end{example} 

The preceding example shows that asymptotic expansivity need
not imply expansivity. However, these notions coincide when
the action has an infinite kernel.
\smallskip

\begin{proposition}
\label{prop:infinite-kernel}
Let $G$ act continuously on $X$. If the kernel is infinite, then $(X,G)$ is asymptotically expansive if and only if it is expansive.  
\end{proposition}

\begin{proof}
It is easy to verify that an expansive action is asymptotically expansive. Conversely, suppose that $\delta$ is an asymptotic
expansivity constant, and let
$(x,y)\in R_\delta^{(X,G)}$.
If $x\ne y$, put $\varepsilon=\frac{d(x,y)}{2}$. 
Since every element of the kernel $K$ fixes both $x$ and $y$, we have
$d(kx,ky)=d(x,y)>\varepsilon \text{ for every }k\in K$. 
Consequently,
$K\subseteq
\{g\in G:d(gx,gy)\ge\varepsilon\}$. 
The set on the right is therefore infinite, contradicting asymptotic expansivity of
$(X,G)$. Hence, $x=y$ and thus, 
$R_\delta^{(X,G)}=\Delta_X$.
Therefore, $(X,G)$ is expansive with an expansivity constant $\delta$. 
\end{proof}

Additionally, we now assume that $G$ is an amenable group for the study of mean asymptotic expansivity and mean proximal expansivity.    
\smallskip

\begin{definition}
The action $(X,G)$ is said to be
\emph{$\mathcal{F}$-mean asymptotically expansive} if there exists
$\delta>0$ such that 
$(x,y)\in R_{\delta}^{(X,G)}$ implies 
\[\lim_{n\to\infty}
\frac{1}{|F_n|}
\sum_{g\in F_n}d(gx,gy)
=
0.
\]
Such a constant $\delta$ is called an
\emph{$\mathcal{F}$-mean asymptotic expansivity constant}.
\end{definition}
\smallskip

\begin{lemma}
\label{Lemma}
For $\delta>0$, the set $R_\delta^{(X,G)}$ is a compact and 
$G$-invariant subset of $X\times X$. 
\end{lemma}

\begin{proof}
For each $g\in G$, define
$R_{\delta,g}=\left\{(x,y)\in X\times X:
d(gx,gy)\leq\delta
\right\}$. Since the action of $g$ and the metric $d$ are continuous,
$R_{\delta,g}$ is closed in $X\times X$. Moreover,
$R_\delta^{(X,G)}
=
\bigcap_{g\in G}R_{\delta,g}$. 
Therefore, $R_\delta^{(X,G)}$ is closed in $X\times X$. Since $X\times X$
is compact, $R_{\delta}^{(X,G)}$ is compact. 

Now we show that  $R_\delta^{(X,G)}$ is $G$-invariant subset of $X\times X$. Let $(x,y)\in R_\delta^{(X,G)}$
and let $h\in G$. For every $g\in G$,
$d(g(hx),g(hy))
=
d((gh)x,(gh)y)
\leq
\delta$ 
because $gh\in G$ and $(x,y)\in R_\delta^{(X,G)}$. Hence, $(hx,hy)\in R_\delta^{(X,G)}$. Thus, $hR_{\delta}^{(X,G)}\subseteq R_{\delta}^{(X,G)}$. Applying the same argument to $h^{-1}$, we get $R_{\delta}^{(X,G)}\subset hR_{\delta}^{(X,G)}$. Therefore, $hR_{\delta}^{(X,G)}=R_{\delta}^{(X,G)}$ and hence, $R_{\delta}^{(X,G)}$ is $G$-invariant. 
\end{proof} 

\begin{proposition}
\label{invariant-measure}
$(X,G)$ is $\mathcal{F}$-mean asymptotically expansive with $\mathcal{F}$-mean asymptotic expansivity constant $\delta$ if and only if every $G$-invariant Borel probability measure $\nu$ on 
$R_\delta^{(X,G)}$ satisfies $\nu(\Delta_X)=1$. 
\end{proposition}

\begin{proof}
Assume that $(X,G)$ is $\mathcal{F}$-mean asymptotically expansive with $\mathcal{F}$-mean asymptotic expansivity constant $\delta$. 
 For every $n\in\mathbb{N}$ and every $(x,y)\in R_{\delta}^{(X,G)}$, define
\[
D_{F_n}(x,y)
=
\frac{1}{|F_n|}
\sum_{g\in F_n}d(gx,gy).
\] 	
\noindent Let $\nu$ be a $G$-invariant Borel probability measure on $R_{\delta}^{(X,G)}$. Since $(X,G)$ is $\mathcal{F}$-mean asymptotically expansive, we have $\lim\limits_{n\to\infty} D_{F_n}(x,y)=0$ for all $(x,y)\in R_{\delta}^{(X,G)}$. Moreover,
$0\leq D_{F_n}(x,y)\leq\operatorname{diam}(X)$
for all $(x,y)\in R_{\delta}^{(X,G)}$ and $n\in\mathbb{N}$. 
So, by the dominated convergence theorem,
\[
\lim_{n\to\infty}
\int_{R_{\delta}^{(X,G)}}D_{F_n}(x,y)\,d\nu(x,y)
=
0.
\]
\noindent On the other hand, since $\nu$ is $G$-invariant,
\begin{align*}
\int_{R_{\delta}^{(X,G)}}D_{F_n}(x,y)\,d\nu(x,y)
&=
\frac{1}{|F_n|}
\sum_{g\in F_n}
\int_{R_{\delta}^{(X,G)}}d(gx,gy)\,d\nu(x,y)
\\
&=
\frac{1}{|F_n|}|F_n|
\int_{R_{\delta}^{(X,G)}}d(x,y)\,d\nu(x,y)=
\int_{R_{\delta}^{(X,G)}}d(x,y)\,\,d\nu(x,y). 
\end{align*}
Therefore, $\int_{R_{\delta}^{(X,G)}}d\,\,d\nu=0$. It follows that $d(x,y)=0$ for almost all $(x,y)\in R_{\delta}^{(X,G)}$. Since  $\nu\left(R_{\delta}^{(X,G)}\right)=1$ and $d^{-1}(0)=\Delta_X$, 
we conclude that $\nu(\Delta_X)=1$.
\smallskip

Conversely, every $G$-invariant Borel probability measure $\nu$ on 
$R_\delta^{(X,G)}$ satisfies $\nu(\Delta_X)=1$. Suppose \((X,G)\) is not \(\mathcal F\)-mean asymptotically expansive with constant \(\delta\). Then there exists $(x,y)\in R_{\delta}^{(X,G)}$ such that \[\limsup\limits_{n\to\infty}
\frac{1}{|F_n|}
\sum\limits_{g\in F_n}d(gx,gy)>0\]
and hence
\[\limsup\limits_{n\to\infty}
\sup\limits_{(x,y)\in R_{\delta}^{(X,G)}}
\frac{1}{|F_n|}
\sum\limits_{g\in F_n}d(gx,gy)>
0.\] Then there exists
$\varepsilon>0$, a sequence $(n_k)_{k\in\mathbb{N}}$ converging to $\infty$, 
and points	$(x_k,y_k)\in R_{\delta}^{(X,G)}$
such that $D_{F_{n_k}}(x_k,y_k)
\geq
\varepsilon$ for every $k\in\mathbb{N}$. Define
\[
\nu_k
=
\frac{1}{|F_{n_k}|}
\sum_{g\in F_{n_k}}\delta_{(gx_k,gy_k)},
\]
where $\delta_{(gx_k,gy_k)}$ denotes the Dirac probability measure at $(gx_k,gy_k)$. By Lemma \ref{Lemma}, $R_{\delta}^{(X,G)}$ is compact and therefore, the space of Borel probability
measures on $R_{\delta}^{(X,G)}$ is weak-$*$ compact (see \cite[Theorem 6.5]{Wa82}). Passing to a
subsequence if necessary, we may assume that
$\nu_k\rightarrow\nu$
in the weak-$*$ topology for some Borel probability measure $\nu$
on $R_{\delta}^{(X,G)}$. We claim that $\nu$ is $G$-invariant. Fix $h\in G$ and let
$\psi:R_{\delta}^{(X,G)}\to\mathbb{R}$
be a continuous function. Then,
\begin{align*}
&\left|
\int_{R_{\delta}^{(X,G)}}\psi(hx,hy)\,d\nu_k(x,y)-
\int_{R_{\delta}^{(X,G)}}\psi(x,y)\,d\nu_k(x,y)
\right|\\
=&
\left|
\frac{1}{|F_{n_k}|}
\sum_{g\in F_{n_k}}\psi(hgx_k,hgy_k)-
\frac{1}{|F_{n_k}|}
\sum_{g\in F_{n_k}}\psi(gx_k,gy_k)
\right|\\
\leq& \frac{1}{|F_{n_k}|}
\left(
\sum_{u\in hF_{n_k}\setminus F_{n_k}}|\psi(ux_k,uy_k)|
+
\sum_{u\in F_{n_k}\setminus hF_{n_k}}|\psi(ux_k,uy_k)|
\right)\\
\leq& \frac{\|\psi\|_{\infty}}{|F_{n_k}|}
\bigl(|hF_{n_k}\setminus F_{n_k}|+|F_{n_k}\setminus hF_{n_k}|\bigr)
=
\|\psi\|_{\infty}
\frac{|hF_{n_k}\triangle F_{n_k}|}{|F_{n_k}|}.
\end{align*}
Since $\mathcal{F}$ is a F\o{}lner sequence,
$\lim\limits_{k\to\infty}
\frac{|hF_{n_k}\triangle F_{n_k}|}{|F_{n_k}|}
=
0$.  
Hence, we obtain
\[
\int_{R_{\delta}^{(X,G)}}\psi(hx,hy)\,d\nu(x,y)
=\int_{R_{\delta}^{(X,G)}}\psi(x,y)\,d\nu(x,y).
\]
\noindent It follows that $\nu$ is $G$-invariant. Furthermore,
\[\int_{R_{\delta}^{(X,G)}}d\,\,d\nu=\lim_{k\to\infty}\int_{R_{\delta}^{(X,G)}}d\,\,d\nu_k=\lim_{k\to\infty} D_{F_{n_k}}(x_k,y_k)\geq\varepsilon.\]
Thus $\nu(\Delta_X)<1$,
a contradiction. So, $(X,G)$ is $\mathcal{F}$-mean asymptotically expansive.   
\end{proof}

\begin{theorem}\label{folner-independence}
Suppose that $(X,G)$ is $\mathcal{F}$-mean asymptotically expansive. Then, $(X,G)$ is $\mathcal{E}$-mean asymptotically expansive for every other F\o{}lner sequence $\mathcal{E}=\{E_n\}_{n\in\mathbb{N}}$ in $G$. Moreover, the same mean asymptotic expansivity constant works for every F\o{}lner sequence.    
\end{theorem}

\begin{proof}
Let $\delta$ be an $\mathcal{F}$-mean asymptotic expansivity constant. By Proposition \ref{invariant-measure}, every
$G$-invariant Borel probability measure $\nu$ on $R_{\delta}^{(X,G)}$
satisfies $\nu(\Delta_X)=1$. This condition does not involve the particular F\o{}lner sequence
$\mathcal{F}$. Now let $\mathcal{E}=\{E_n\}_{n\in\mathbb{N}}$ be an arbitrary F\o{}lner sequence. Applying
Proposition \ref{invariant-measure} to
$\mathcal{E}$, we obtain that
for every $y\in\Gamma_{\delta}^{G}(x)$, 
\[
\lim_{n\to\infty}
\frac{1}{|E_n|}
\sum_{g\in E_n}d(gx,gy)
=
0.
\]
Therefore, $(X,G)$ is $\mathcal{E}$-mean asymptotically expansive
with the same mean asymptotic expansivity constant $\delta$. 
\end{proof}

\begin{remark}
Theorem \ref{folner-independence} shows that mean asymptotic expansivity
is independent of the choice of the F{\o}lner sequence.
Hence, we simply say that $(X,G)$ is mean asymptotically
expansive, without specifying a F{\o}lner sequence. Similarly, by applying the argument of
Proposition \ref{invariant-measure} to $X\times X$ in place of
$R_\delta^{(X,G)}$, we see that mean asymptoticity
is also independent of the choice of the F{\o}lner
sequence. Thus, we may simply call $(X,G)$
a mean asymptotic system.
\end{remark}
\smallskip  

\begin{proposition}\label{AE-implies-MAE}
If $(X,G)$ is asymptotically expansive, then it is mean asymptotically expansive.  
\end{proposition}

\begin{proof}
Let $\delta$ be an asymptotic expansivity constant. 
Fix $y\in\Gamma_{\delta}^{G}(x)$
and let $\varepsilon>0$.
By assumption, there exists a finite subset $K_{\varepsilon}\subseteq G$
such that $d(gx,gy)<\varepsilon$
for every $g\in G\setminus K_{\varepsilon}$. 
Let $M=\operatorname{diam}(X)$. For every $n\in\mathbb{N}$, 
\begin{align*}
\frac{1}{|F_n|}
\sum_{g\in F_n}d(gx,gy)
&=
\frac{1}{|F_n|}
\sum_{g\in F_n\setminus K_{\varepsilon}}
d(gx,gy)+\frac{1}{|F_n|}\sum_{g\in F_n\cap K_{\varepsilon}}d(gx,gy)\\
&\leq
\varepsilon+M\frac{|F_n\cap K_{\varepsilon}|}{|F_n|}\leq\varepsilon+M\frac{|K_{\varepsilon}|}{|F_n|}.
\end{align*}
Since $G$ is infinite and $\mathcal{F}$ is a F\o{}lner sequence, we have $\lim\limits_{n\to\infty}|F_n|=\infty$. 
Therefore,
\[
\limsup_{n\to\infty}
\frac{1}{|F_n|}
\sum_{g\in F_n}d(gx,gy)
\leq
\varepsilon.
\]
As $\varepsilon>0$ is arbitrary, we have
$\lim\limits_{n\to\infty}
\frac{1}{|F_n|}
\sum\limits_{g\in F_n}d(gx,gy)
=
0$ and hence, $(X,G)$ is mean asymptotically expansive.  
\end{proof} 

We now construct a mean asymptotically expansive group action which is not asymptotically expansive. 
\smallskip

\begin{example}
\label{MAE-but-not-AE}  
For each $k\in\Z$, let $\mathbf{e_k}\in\{0,1\}^{\Z}$ be the sequence defined by
\[
(\mathbf{e_k})_j
=
\begin{cases}
1,&j=k,\\
0,&j\neq k.
\end{cases}
\]
Let $\mathbf0\in \{0,1\}^{\Z}$ be 
defined by
$\mathbf0(h)=0$ for $h\in\Z$. 
Put $a_m=1/m$ for $m\in\N$, and define
$X_0
=
\{\mathbf0\}
\cup
\bigl\{a_m\mathbf{e_k}:m\in\N,\ k\in\Z\bigr\}$. 
Equip $X_0$ with the metric
\[
d_0(\mathbf{x},\mathbf{y})
=
\sum_{j\in\Z}w_j|x_j-y_j|,
\qquad
w_j=\frac{2^{-|j|}}{3}.
\]
The metric $d_0$ induces the subspace topology inherited from $[0,1]^{\Z}$.

We first verify that $X_0$ is compact.  Let $(\mathbf{x_n})$ be a sequence in $X_0$.
After discarding zero terms and passing to a subsequence if necessary, write $\mathbf{x_n}=a_{m_n}\mathbf{e_{k_n}}$. 
If $(m_n)$ is unbounded, pass to a subsequence for which $m_n\to\infty$.
Then
\[
d_0(\mathbf{x_n},\mathbf0)
=a_{m_n}w_{k_n}
\leq\frac{1}{3m_n}
\to 0.
\]
If $(m_n)$ is bounded, pass to a subsequence for which $m_n=m$ is constant.
If $(k_n)$ is bounded, it has a constant subsequence.  If $(k_n)$ is
unbounded, pass to a subsequence for which $|k_n|\to\infty$.  In this case,
\[
d_0(a_m\mathbf{e_{k_n}},\mathbf0)
=\frac{2^{-|k_n|}}{3m}
\to 0.
\]
Thus, every sequence in $X_0$ has a convergent subsequence and hence,
$X_0$ is compact.

Let $\sigma:X_0\to X_0$ be the shift
$(\sigma x)_j=x_{j+1}$. Clearly $\sigma_{|X_0}$ is a homeomorphism. Every point of $X_0$ has at most one nonzero coordinate, and every coordinate
belongs to $[0,1]$.  Hence, for every $\mathbf{x},\mathbf{y}\in X_0$, every $j\in\Z$, and every
$N\geq0$,
$\sum\limits_{p=-N}^{N}|x_{j+p}-y_{j+p}|\leq2$. 
Therefore,
\begin{align}
\label{estimate}   
\frac{1}{2N+1}
\sum_{p=-N}^{N}d_0(\sigma^p\mathbf{x},\sigma^p\mathbf{y})
=
\sum_{j\in\Z}w_j
\left(
\frac{1}{2N+1}
\sum_{p=-N}^{N}|x_{j+p}-y_{j+p}|
\right)\leq
\frac{2}{2N+1}   
\end{align}   

In particular, these averages converge uniformly to zero on $X_0\times X_0$. The action of \(\mathbb Z^2\) on \(X_0\) defined by \((p,q)x=\sigma^p x\) is mean asymptotic by (\ref{estimate}). It is not asymptotic, since the subgroup \(\{0\}\times\mathbb Z\) fixes every point of \(X_0\).

\medskip
Let $\Sigma=\{0,1\}^{\Z^2}$. For $g=(p,q)\in\Z^2$, define
$(\tau^gz)_{i,j}=z_{i+p,j+q}$. 
Equip $\Sigma$ with the metric
\[
\rho(z,w)
=
\sum_{(i,j)\in\Z^2}
c_{i,j}|z_{i,j}-w_{i,j}|,
\qquad
c_{i,j}=\frac{2^{-(|i|+|j|)}}{9}.
\]
It is easy to see that the metric $\rho$ is compatible with the product topology.  If $z\neq w$,
choose $(a,b)\in\Z^2$ such that $z_{a,b}\neq w_{a,b}$.  Then
\[
\rho(\tau^{(a,b)}z,\tau^{(a,b)}w)
\geq
c_{0,0}
\left|
(\tau^{(a,b)}z)_{0,0}-(\tau^{(a,b)}w)_{0,0}
\right|
=\frac{1}{9}>\frac{1}{18}.
\]
Thus $(\Sigma,\Z^2)$ is expansive with expansivity constant $1/18$.

Define $X=X_0\times\Sigma$ with the metric
$D\bigl((x,z),(y,w)\bigr)
=
\max\{d_0(x,y),\rho(z,w)\}$. 
For $(p,q)\in\Z^2$, define
$\alpha^{(p,q)}(x,z)
=
\bigl(\sigma^px,\tau^{(p,q)}z\bigr)$. 
This is an action by homeomorphisms on the compact metric space $X$.  The
action is faithful because the full $\Z^2$-shift is faithful.
Let $F_N=[-N,N]^2\cap\Z^2$, $N\geq0$ 
be a F\o{}lner sequence in $\Z^2$.  
Set $\delta=\frac{1}{18}$. 
Suppose that $P=(x,z)$ and $Q=(y,w)$ satisfy
$D(\alpha^gP,\alpha^gQ)\leq\delta
\quad\text{for every }g\in\Z^2$.
It follows that $\rho(\tau^gz,\tau^gw)\leq\frac{1}{18}$ for every $g\in\Z^2$. Since $(\Sigma,\Z^2)$ is expansive, we get $z=w$.
Therefore, for every $(p,q)\in\Z^2$, we have $D\bigl(\alpha^{(p,q)}P,\alpha^{(p,q)}Q\bigr)
=d_0(\sigma^px,\sigma^py)$. 
Since $|F_N|=(2N+1)^2$, inequality
\eqref{estimate} gives
\begin{align*}
\frac{1}{|F_N|}
\sum_{g\in F_N}D(\alpha^{(p,q)}P,\alpha^{(p,q)}Q)
&=
\frac{1}{(2N+1)^2}
\sum_{p=-N}^{N}\sum_{q=-N}^{N}
d_0(\sigma^px,\sigma^py)\\
&=
\frac{1}{2N+1}
\sum_{p=-N}^{N}d_0(\sigma^px,\sigma^py)\\
&\leq
\frac{2}{2N+1}
\to 0. 
\end{align*}
Hence, $(X,\Z^2)$ is mean asymptotically expansive.

Finally we show that $(X,\Z^2)$ is not asymptotically expansive. 
Let $\eta>0$ be arbitrary.  Choose $m\in\N$ such that
$\frac{1}{3m}<\eta$. 
Fix $z\in\Sigma$, and put
$P_m=(a_me_0,z)$ and 
$Q_m=(\mathbf0,z)$. 
For every $g=(p,q)\in\Z^2$, we have
\[D(\alpha^gP_m,\alpha^gQ_m)=d_0(a_m\sigma^pe_0,\mathbf0)=a_mw_{-p}=\frac{2^{-|p|}}{3m}\leq\frac{1}{3m}<\eta.\]
Set $\varepsilon_m=\frac{1}{6m}>0$. 
For every $q\in\Z$,
\[D\bigl(\alpha^{(0,q)}P_m,\alpha^{(0,q)}Q_m\bigr)
=d_0(a_me_0,\mathbf0)
=\frac{1}{3m}
>\varepsilon_m.
\]
Hence, the action has no asymptotic expansivity constant. Furthermore, every pair in \(R_{\frac{1}{18}}^{(X,G)}\) is mean asymptotic, but not every such pair is asymptotic.
\end{example} 

Now we construct an example which shows that mean asymptotically expansive group actions are weaker than mean asymptotic group actions introduced in \cite{YZ}.    
\medskip

\begin{example}
\label{MAE-not-MA}
Let $X=\{0,1\}^{\mathbb Z^2}$, equipped with the metric
\[
d(\bx,\by)=\frac19\sum_{h\in\mathbb Z^2}
\frac{|\bx(h)-\by(h)|}{2^{\|h\|_1}},
\text{ where }\|h\|_1=\|(h_1,h_2)\|_1=|h_1|+|h_2|.
\]
The metric is well defined and induces the product topology.
In particular, $X$ is an infinite compact metric space. 

For $g\in\mathbb Z^2$, define $T^g:X\to X$ by
$(T^g \bx)(h)=\bx(h+g)$.  
Each $T^g$ is a homeomorphism with inverse $T^{-g}$, and
$T^{g+k}=T^g\circ T^k$. Thus $T$ defines a continuous
$\mathbb Z^2$-action. The action is faithful, since every
nonzero shift moves the configuration whose only nonzero
coordinate is the origin.

We claim that $(X,\Z^2)$ is expansive.
If $\bx,\by\in X$ are distinct, then choose $(h,k)\in\mathbb Z^2$
such that $\bx(h,k)\neq \by(h,k)$. Then
\[
d(T^{(h,k)}\bx,T^{(h,k)}\by)
\geq\frac19
\left|(T^{(h,k)}\bx)(0,0)-(T^{(h,k)}\by)(0,0)\right|
=\frac{1}{9}.
\]
Hence, the action is expansive and, in particular, it is 
mean asymptotically expansive.

Let $\mathcal F=\{F_n\}_{n\in\mathbb{N}}$ be any F{\o}lner sequence in $\mathbb Z^2$. 
Now we show that $(X,\Z^2)$ is not $\mathcal F$-mean asymptotic. Let $\mathbf0,\mathbf1\in X$ be 
defined by
$\mathbf0(h)=0$ and 
$\mathbf1(h)=1$. 
Both elements are fixed by every $T^g$, and
\[
d(\mathbf0,\mathbf1)
=\frac19\sum_{h\in\mathbb Z^2}2^{-\|h\|_1}=1.
\]
Therefore, for each $n\in\mathbb N$,
$\frac1{|F_n|}
\sum\limits_{g\in F_n}d(T^g\mathbf0,T^g\mathbf1)=1$. 
Hence, the action is neither 
$\mathcal F$-mean asymptotic nor $\mathcal F$-mean proximal.
\end{example} 

\section{Mean Proximal Expansivity} 

\begin{definition}
The action $(X,G)$ is said to be
\emph{$\mathcal{F}$-mean proximally expansive} if there exists
$\delta>0$ such that 
$(x,y)\in R_{\delta}^{(X,G)}$ implies 
\[\liminf_{n\to\infty}
\frac{1}{|F_n|}
\sum_{g\in F_n}d(gx,gy)
=
0.
\]
Such a constant $\delta$ is called an
\emph{$\mathcal{F}$-mean proximal expansivity constant}. 
\end{definition} 
\medskip

For a F{\o}lner sequence \(\mathcal F=\{F_n\}\), we write
\[
A(F_n,f)(x)
=\frac1{|F_n|}\sum_{g\in F_n}f(gx).
\]

\begin{theorem}[Pointwise Ergodic Theorem]
\label{Pointwise-ergodic-theorem}(\cite[Theorem 1.2]{L})
Let $G$ be an amenable group acting on a measure space
$(X,\mathcal{B},\mu)$ by measure-preserving transformations,
and let $\{F_n\}$ be a tempered F{\o}lner sequence.
Then, for every $f\in L^1(\mu)$, there exists a $G$-invariant
function $\bar{f}\in L^1(\mu)$ such that
$\lim\limits_{n\to\infty} A(F_n,f)(x)=\bar{f}(x)$ a.e. 
\end{theorem}
\smallskip

\begin{theorem}
\label{Tempered-MPE-iff-MAE}
$(X,G)$ is $\mathcal{F}$-mean proximally expansive with constant $\delta$ for some tempered F{\o}lner sequence $\mathcal{F}$ if and only if it is mean asymptotically expansive with the same constant.   
\end{theorem} 

\begin{proof}
Let $\mathcal{F}=\{F_n\}_{n\in\mathbb{N}}$ be a tempered F{\o}lner sequence. Assume that $(X,G)$ is $\mathcal{F}$-mean proximally expansive with constant $\delta$. Let \(\nu\) be any \(G\)-invariant Borel probability measure on \(R_\delta^{(X,G)}\). Define
$\varphi:R_\delta^{(X,G)}\longrightarrow[0,\infty)$ by $\varphi(x,y)=d(x,y)$. Since \(X\) is compact, \(\varphi\) is continuous and bounded. In particular, $\varphi\in L^1(\nu)$. Because \(\mathcal F\) is tempered, Theorem \ref{Pointwise-ergodic-theorem}  gives convergence of
\begin{equation}
\label{PET} 
D_{F_n}(x,y)
=
\frac1{|F_n|}\sum_{g\in F_n}\varphi(gx,gy)
\text{ for } \nu \text{-almost every } (x,y)\in R_\delta^{(X,G)}.
\end{equation} 
By $\mathcal{F}$-mean proximal expansivity, we have  

\begin{equation}
\label{MPE} 
\liminf_{n\to\infty}D_{F_n}(x,y)=0 \text{ for all } (x,y)\in R_\delta^{(X,G)}.
\end{equation} 

Combining (\ref{PET}) and (\ref{MPE}), we obtain $\lim\limits_{n\to\infty} D_{F_n}(x,y)=0$ for $\nu$-almost every $(x,y)\in R_\delta^{(X,G)}$. Since
\(0\le D_{F_n}(x,y)\le\operatorname{diam}(X)\), the dominated convergence theorem  implies that  
\[
\lim_{n\to\infty}\int_{R_\delta^{(X,G)}} D_{F_n}(x,y)\,d\nu(x,y)=0.
\]
Since $\nu$ is $G$-invariant, we get that
\begin{align*}
\int_{R_{\delta}^{(X,G)}}D_{F_n}(x,y)d\nu(x,y)
&=\frac{1}{|F_n|}\sum\limits_{g\in F_n}\int_{R_{\delta}^{(X,G)}}\varphi(gx,gy)d\nu(x,y)\\
&=\frac{1}{|F_n|}|F_n|
\int_{R_{\delta}^{(X,G)}}\varphi(x,y)\,d\nu(x,y)
=\int_{R_{\delta}^{(X,G)}}\varphi(x,y)d\nu(x,y) 
\end{align*}
Hence, \[\int_{R_\delta^{(X,G)}}\varphi(x,y)\,d\nu(x,y)=0.\]
Therefore, $\varphi(x,y)=d(x,y)=0$, i.e. $x=y$ for $\nu$-almost every $(x,y)\in R_{\delta}^{(X,G)}$. Thus, \(\nu(\Delta_X)=1\). Now, Proposition \ref{invariant-measure} implies that $(X,G)$ is $\mathcal{F}$-mean asymptotically expansive with constant $\delta$ and Theorem \ref{folner-independence} implies that $(X,G)$ is mean asymptotically expansive with the same constant. Conversely, mean asymptotic expansivity implies \(\mathcal F\)-mean proximal expansivity along every F{\o}lner sequence, since convergence to zero implies that the lower limit is zero. 
\end{proof}

\begin{corollary}
Suppose that $(X,G)$ is
$\mathcal F$-mean proximally expansive for
some tempered F{\o}lner sequence $\mathcal F$.
Then $(X,G)$ is $\mathcal E$-mean proximally
expansive for every F{\o}lner sequence
$\mathcal E$ in $G$. Moreover, the same
mean proximal expansivity constant works
for every such sequence.
\end{corollary}

We now construct an action that is \(\mathcal F\)-mean proximal, and hence \(\mathcal F\)-mean proximally expansive, but not mean asymptotically expansive. The same action fails to be \(\mathcal E\)-mean proximally expansive for another  F{\o}lner sequence \(\mathcal E\). This means unlike mean asymptotic expansivity, mean proximal expansivity is not independent of the choice of the  F{\o}lner sequence. The F{\o}lner sequence $\mathcal F$ constructed below is
necessarily non-tempered.  If $\mathcal F$ were tempered,
this would contradict Theorem \ref{Tempered-MPE-iff-MAE}.
\medskip

\begin{example} 
\label{MPE-but-not-MAE} 
Equip $[0,1]^{\mathbb Z}$ with the compatible metric
$d(u,v)=\frac13\sum\limits_{j\in\mathbb Z}
\frac{|u(j)-v(j)|}{2^{|j|}}$,   
and let $T$ denote the shift homeomorphism defined by
$(Tu)(j)=u(j+1),\quad j\in\mathbb Z$. 
Note that $d(u,v)\leq1$ for all $u,v\in[0,1]^{\mathbb Z}$.
Let $\mathbf0\in [0,1]^{\mathbb Z}$ be defined by $\mathbf0(h)=0$ for all $h\in \mathbb{Z}$.  

For each $k\geq1$, put $p_k=2^{k^2+10}$, and define
\[
Y=
\left\{
y\in\{0,1\}^{\mathbb Z}:
\begin{array}{l}
\forall k\geq1\,
\forall r\in\mathbb Z\,
\exists s\in\{r,r+1,\ldots,r+p_k+k-1\}
\,\text{such that}\\
y(s)=\cdots=y(s+k-1)=0
\end{array}
\right\}.
\]
The defining conditions are closed and shift-invariant.
Thus $Y$ is a compact shift-invariant subspace of
$\{0,1\}^{\mathbb Z}$.
Every point of $Y$ contains arbitrarily long blocks of zeros.
By shifting the centers of these blocks to the origin, we obtain
$\mathbf0\in
\overline{\{T^j y:j\in\mathbb Z\}}$ for every $y\in Y$.\\
    
We next construct a point of $Y$ with positive lower density of ones.
For each $k\geq1$, let
\[
B_k=
\bigcup_{q\in\mathbb Z}
\left\{
qp_k+\frac{p_k}{2},\ldots,
qp_k+\frac{p_k}{2}+k-1
\right\},
\]
and define $a\in\{0,1\}^{\mathbb Z}$ by
\[
a(j)=
\begin{cases}
0,& j\in\displaystyle\bigcup_{k\geq1}B_k,\\
1,& \text{otherwise}.
\end{cases}
\]
For every $k$, the set $B_k$ places a block of $k$ zeros every $p_k$ coordinates. Hence every interval of length $p_k+k$
contains such a block, and therefore $a\in Y$.
    
We show that these zero blocks occupy only a small proportion of the nonnegative coordinates. 
Write $I_N=\{0,1,\ldots,N-1\}$. Since $k<\frac{p_k}{2}$, the blocks in $B_k$ corresponding to $q<0$ lie entirely in the negative coordinates. The first nonnegative block starts at $\frac{p_k}{2}$. That means that if $p_k>2N$, then
$B_k\cap I_N=\varnothing$. Moreover,
$|B_k\cap I_N|
\leq k\left(\frac{N}{p_k}+1\right)$.
Consequently,
\begin{align*}
\bigl|\{j\in I_N:a(j)=0\}\bigr|
&\leq
N\sum_{k\geq1}\frac{k}{p_k}
+\sum_{p_k\leq2N}k.
\end{align*}
Now $\sum_{k\geq1}\frac{k}{p_k}
\leq
\frac1{2^{10}}\sum_{k\geq1}\frac{k}{2^k}
=\frac1{512}<\frac14$. Also $p_k\leq 2N$ implies $k^2+10\leq\log_2(2N)$ and hence $\sum_{p_k\leq2N}k\leq \frac{\log_2(2N)+\sqrt{\log_2(2N)}}{2}$. Taking $N\to\infty$,  we obtain
\begin{equation}\label{density-ones}
\liminf_{N\to\infty}
\frac1N\sum_{j=0}^{N-1}a(j)\geq 1-\frac{1}{4}=\frac34.
\end{equation}
Now, define
$X=\bigcup_{m\geq1}\frac1mY$.
Equip $X$ with the restriction of $d$.
Each set $\frac1mY$ is compact, contains $\mathbf0$, and satisfies
$\sup_{u\in\frac1mY}d(u,\mathbf0)\leq\frac1m$. 
It follows that $X$ is compact. 
Furthermore, $X$ is shift-invariant, so $T$ restricts to a
homeomorphism of $X$. For every $u\in X$, the orbit closure of $u$ contains $\mathbf0$.
Thus $\{\mathbf0\}$ is the unique minimal subset of $X$. 
For $u,v\in X$, let $Z=\overline{\{(T^j u,T^j v):j\in\mathbb Z\}}$. Choose a nonempty minimal closed invariant subset $M\subset Z$. Each coordinate projection of $M$ is a minimal subset of $X$. Since $\{\mathbf{0}\}$ is the unique minimal subset of $X$, so both projections equal $\{\mathbf{0}\}$. Hence $M=\{(0,0)\}$. 
That means
\begin{equation}\label{orbit-closure}
(\mathbf0,\mathbf0)\in
\overline{\{(T^j u,T^j v):j\in\mathbb Z\}}
\text{ for every }(u,v)\in X\times X.
\end{equation}

For $n\geq1$ and $t\in\mathbb Z$, define
\[U_{n,t}=
\left\{
(u,v)\in X\times X:
d(T^{t+j}u,T^{t+j}v)<\frac1n
\text{ for every }0\leq j<n
\right\}.\] 
These sets are open in $X\times X$. 
For fixed $n\geq 1$, define
\[
V_n=
\bigcap_{j=0}^{n-1}
\left\{
(x,y)\in X\times X:
d(T^j x,T^j y)<\frac1n
\right\}.
\]
Each map $(x,y)\mapsto d(T^j x,T^j y)$ is continuous,
because $T^j$ and $d$ are continuous.
Thus $V_n$ is open, being a finite intersection of open sets.
Moreover, $(\mathbf0,\mathbf0)\in V_n$, so $V_n$ is an
open neighbourhood of $(\mathbf0,\mathbf0)$.
By definition of $V_n$,
\[
(x,y)\in V_n \text{ implies }
d(T^j x,T^j y)<\frac1n
\qquad (0\leq j<n).
\]
By \eqref{orbit-closure}, the orbit of every $(u,v)$ meets $V_n$. Therefore 
$X\times X=\bigcup_{t\in\mathbb Z}U_{n,t}$ for $n\geq1$.
Choose a finite subcover
$X\times X=\bigcup_{i=1}^{q_n}U_{n,t_{n,i}}$. 
Let $\mathcal F=(F_\ell)_{\ell\geq1}$ be the sequence obtained
by concatenating, for $n\geq 1$, the finite lists
$I_n, t_{n,1}+I_n,\ldots,
t_{n,q_n}+I_n$.
Every set in the $n$th list is an interval of length $n$.
For any $h\in\mathbb Z$ and any interval $F$ in that list,
\[
\frac{|(h+F)\triangle F|}{|F|}
\leq\frac{2|h|}{n}.
\]
Since each list is finite, $|F_\ell|\to\infty$. Thus $\mathcal F$ is a
F{\o}lner sequence in $\mathbb Z$.
	
We first prove that $(X,\Z)$ is $\mathcal{F}$-mean proximally expansive.
Let $u,v\in X$. For each $n$, choose $i_n$ such that
$(u,v)\in U_{n,t_{n,i_n}}$. This implies 
\[
d(T^{t_{n,i_n}+j}u,T^{t_{n,i_n}+j}v)<\frac1n
\qquad(0\leq j<n).
\]
It follows that 
\[
\sum_{g\in t_{n,i_n}+I_n}
d(T^g u,T^g v)<1.
\]
Therefore,
\[
\liminf_{\ell\to\infty}
\frac1{|F_\ell|}
\sum_{g\in F_\ell}d(T^g u,T^g v)=0.
\]
Hence the action is $\mathcal F$-mean proximal. In particular it is $\mathcal F$-mean proximally expansive.
	
Finally, we show that $(X,\Z)$ is not
$\mathcal F$-mean asymptotically expansive.
Let $\delta>0$ and choose $m\geq1$
such that $1/m\leq\delta$. Put
$u=\frac1m a,\,\, v=\mathbf0\in X$. 
For every $g\in\mathbb Z$,
$d(T^g u,T^g v)\leq\frac1m\leq\delta$. 
On the other hand,
$d(T^g u,\mathbf0)\geq\frac{a(g)}{3m}$ for all $g\in\Z$. 
Using \eqref{density-ones}, we obtain
\[
\liminf_{n\to\infty}
\frac1n\sum_{g=0}^{n-1}d(T^g u,\mathbf0)
\geq\frac1{4m}.
\]
Since $\delta>0$ is arbitrary, $(X,\Z)$ is neither $\{I_n\}$-mean asymptotically expansive nor $\{I_n\}$-mean proximally expansive. Using Theorem \ref{folner-independence}, the action is not mean asymptotically expansive.
\end{example} 
\smallskip

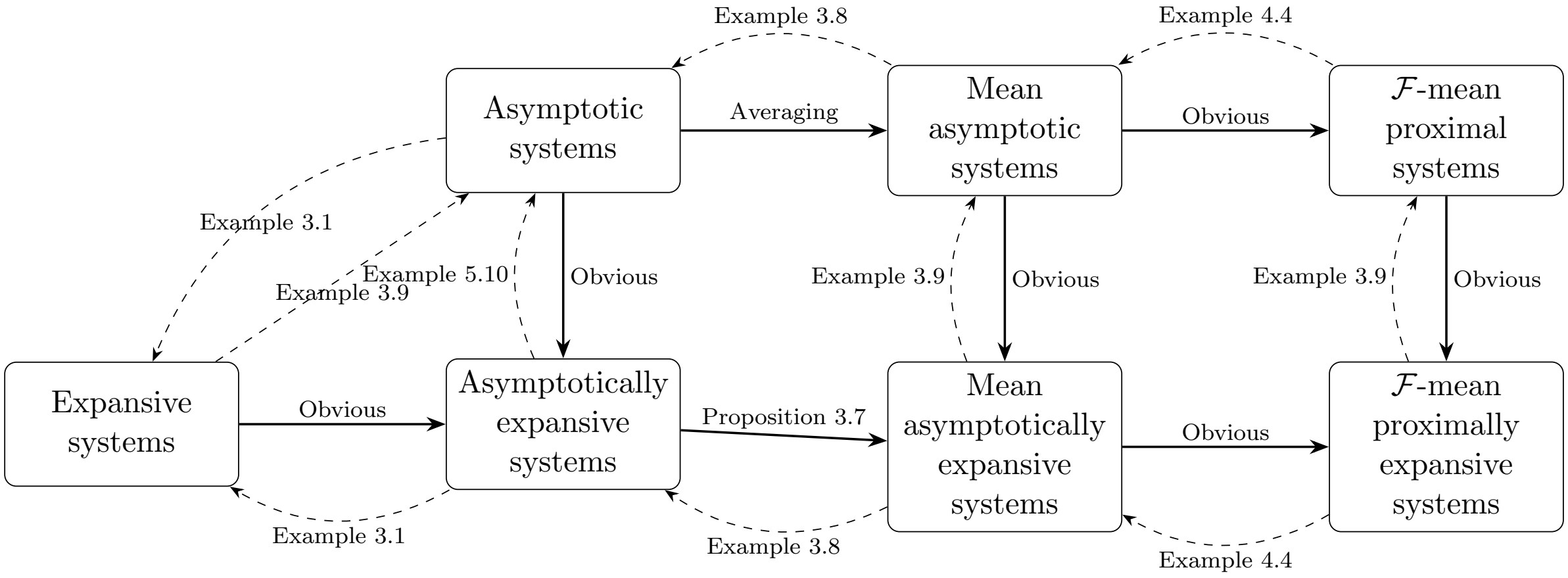
\begin{figure}[H]
\begin{center}
{\bfseries\large
For continuous actions of countably infinite amenable groups\\
on compact metric spaces}
\end{center}
\medskip

\centering
\resizebox{\linewidth}{!}
{
\begin{tikzpicture}[
>=Stealth,
node distance=2cm and 2.5cm,
box/.style={
draw,
rounded corners,
text width=2.55cm,
minimum width=2.8cm,
minimum height=1.5cm,
inner sep=4pt,
align=center,
font=\small
},
explanation/.style={font=\scriptsize,inner sep=2pt}
]
\node[box] (AS) {Asymptotic\\ systems};
\node[box] (MAS) [right=of AS] {Mean\\ asymptotic systems};
\node[box] (MPS) [right=of MAS]{$\mathcal F$-mean\\proximal systems};
\node[box] (AE) [below=of AS] {Asymptotically\\expansive systems};
\node[box] (E) [left=of AE] {Expansive systems};
\node[box] (MAE) [below=of MAS]
{Mean\\asymptotically\\expansive systems}; 
\node[box] (MPE) [below=of MPS]
{$\mathcal F$-mean\\proximally\\expansive systems}; 
\draw[->,thick] (AS) --
node[explanation,above] {Averaging} (MAS);
\draw[->,thick] (MAS) --
node[explanation,above] {Obvious} (MPS);
\draw[->,thick] (E) --
node[explanation,above] {Obvious} (AE);   
\draw[->,thick] (AE) --
node[explanation,above] {Proposition \ref{AE-implies-MAE}} (MAE);
\draw[->,thick] (MAE) --
node[explanation,above] {Obvious} (MPE);
\draw[->,thick] (AS) --
node[explanation,right] {Obvious} (AE);
\draw[->,thick] (MAS) --
node[explanation,right] {Obvious} (MAE);
\draw[->,thick] (MPS) --
node[explanation,right] {Obvious} (MPE);
\draw[->,dashed] (MAS) to[bend right=30]
node[explanation,above] {Example \ref{MAE-but-not-AE}} (AS);
\draw[->,dashed] (MPS) to[bend right=30]
node[explanation,above] {Example \ref{MPE-but-not-MAE} } (MAS);
\draw[->,dashed] (AS) to[bend right=30]
node[explanation,below] {Example \ref{AsympExpbutnotExp} } (E);
\draw[->,dashed] (AE) to[bend left=30]
node[explanation,below] {Example \ref{AsympExpbutnotExp} } (E);
\draw[->,dashed] (E) to[bend right=0]
node[explanation,below] {Example \ref{MAE-not-MA}} (AS);    
\draw[->,dashed] (MAE) to[bend left=30]
node[explanation,below] {Example \ref{MAE-but-not-AE}} (AE);
\draw[->,dashed] (MPE) to[bend left=30]
node[explanation,below] {Example \ref{MPE-but-not-MAE}}(MAE); 
\draw[->,dashed] (AE) to[bend left=24]
node[explanation,left] {Example \ref{AE-NA}} (AS); 
\draw[->,dashed] (MAE) to[bend left=24]
node[explanation,left] {Example \ref{MAE-not-MA}} (MAS);
\draw[->,dashed] (MPE) to[bend left=24]
node[explanation,left] {Example \ref{MAE-not-MA}} (MPS);
\end{tikzpicture}
}
\caption{\centering Solid arrows denote implications and dashed arrows denote non-implications.} 
\label{fig:expansivity-diagram}
\end{figure}

For tempered \(\mathcal F\), the two mean notions in each row are equivalent; the reverse non-implications supplied by Example \ref{MPE-but-not-MAE}  concern a non-tempered sequence.
\smallskip

\begin{theorem}
\label{MP-implies-P} 
Let $(X,G)$ be $\mathcal{F}$-mean proximally expansive. Then, the following hold:  
\begin{enumerate}
\item [(a)] If $H\leq G$ be such that $[G:H]$ is finite, then $\Fix(X,H)$ is finite. 
\item [(b)] If, in addition, $G$ is finitely generated, then $\Per(X,G)$ is at most countable.  
\end{enumerate} 
\end{theorem}

\begin{proof}
Let $\delta$ be an $\mathcal F$-mean proximal expansivity constant for $(X,G)$.\\
(a) Since $H$ has finite index in $G$, choose left coset
representatives $r_1,\ldots,r_q$ such that
\[
G=\bigsqcup_{i=1}^{q}r_iH.
\]
Since the maps $x\mapsto r_i x$ $(1\leq i\leq q)$ are uniformly continuous, there exists $\eta>0$ such that for all $i=1,\ldots,q$, we have
\[
d(x,y)<\eta
\quad \text{ implies } \quad
d(r_i x,r_i y)<\delta.
\]
Suppose that $x,y\in\operatorname{Fix}(X,H)$ and $d(x,y)<\eta$.
For any $g\in G$, write $g=r_i h$ with $h\in H$. Since $hx=x$
and $hy=y$, we obtain
$d(gx,gy)=d(r_i x,r_i y)<\delta$. 
Since $(X,G)$ is $\mathcal F$-mean proximally expansive, we get that 
\[\liminf_{n\to\infty}
\frac{1}{|F_n|}\sum_{g\in F_n}d(gx,gy)=0.\]
If $x\neq y$, then injectivity of each map $x\mapsto r_i x$ implies $c=\min_{1\leq i\leq q}d(r_i x,r_i y)>0$. 
Consequently, $d(gx,gy)\geq c$ for every $g\in G$, and hence
\[
\frac{1}{|F_n|}\sum_{g\in F_n}d(gx,gy)\geq c
\qquad\text{for all }n\in\mathbb{N}.
\]
which is not possible. Thus, we must have $x=y$. Then, it follows that any two distinct points of
$\operatorname{Fix}(X,H)$ are at least $\eta$ apart. Since $X$ is compact, we conclude that $\operatorname{Fix}(X,H)$ is finite. 
\medskip
	
\noindent (b) Suppose $G$ is finitely generated. For $x\in X$, let $G_x=\{g\in G:gx=x\}$ be the stabilizer of $x$. If $x$ has finite orbit, then its stabilizer $G_x$ has finite index and
$x\in\Fix(X,G_x)$. A finitely generated group has only countably many subgroups of finite index. Therefore,
\[
\Per(X,G)
\subseteq
\bigcup_{[G:H]<\infty}\Fix(X,H)
\]
which is a countable union of finite sets. So, we conclude that $Per(X,G)$ is at most countable.    
\end{proof} 

\begin{remark}
Since asymptotic expansivity $\Longrightarrow$ mean asymptotic expansivity $\Longrightarrow$ $\mathcal{F}$-mean proximal expansivity, Theorem \ref{MP-implies-P} also holds with the assumption of either asymptotic expansivity or mean asymptotic expansivity.     
\end{remark} 

The example constructed in \cite{LSXXarXiv} shows that there are countably infinite group actions which can be distal and expansive, simultaneously. Here, we show that for distal actions, the class of expansive, asymptotically expansive, mean asymptotically expansive and $\mathcal{F}$-mean proximally expansive group actions are the same.  
\medskip

\begin{proposition}
\label{Distal}
A distal action $(X,G)$ is $\mathcal F$-mean proximally expansive if and only if it is expansive. 
\end{proposition}

\begin{proof}
Let $\delta$ be an $\mathcal F$-mean proximal expansivity constant and let $(x,y)\in R_\delta^{(X,G)}$.
If $x\neq y$, then by the distality of $(X,G)$ we have $c=\inf_{g\in G}d(gx,gy)>0$. Then, $\frac1{|F_n|}\sum_{g\in F_n}d(gx,gy)\geq c$ for each $n\in\mathbb{N}$, a contradiction.
Thus, $R_\delta^{(X,G)}=\Delta_X$. This means that $(X,G)$ is expansive. 

Conversely, assume that $R_\delta^{(X,G)}=\Delta_X$. So, if $(x,y)\in R_\delta^{(X,G)}$, then $d(gx,gy)=0$ for all $g\in G$. Therefore, $\liminf\limits_{n\to \infty} \frac{1}{|F_n|}\sum\limits_{g\in F_n} d(gx,gy)=0$ and hence, $(X,G)$ is $\mathcal{F}$-mean proximally expansive. 
\end{proof} 

\begin{remark}
Since expansivity $\Longrightarrow$ asymptotic expansivity $\Longrightarrow$ mean asymptotic expansivity $\Longrightarrow$ $\mathcal{F}$-mean proximal expansivity, Proposition \ref{Distal} proves that these classes coincide for a distal action.    
\end{remark} 
\medskip

\begin{corollary}
\label{equicontinuous-finite} 
An equicontinuous action $(X,G)$ is
$\mathcal F$-mean proximally expansive if and only if $X$ is finite. 
\end{corollary}

\begin{proof}
It is well-known that an equicontinuous action is distal. If $(X,G)$ is equicontinuous and $\mathcal F$-mean proximally expansive, then by Proposition~\ref{Distal} it is expansive. Let $\delta$ be an expansive constant for $(X,G)$. By the equicontinuity of $(X,G)$, there exists $\eta>0$ such that $d(x,y)<\eta$ implies $d(gx,gy)<\delta$ for all $g\in G$ and therefore, we must have $x=y$. Thus, distinct points of $X$ are at least $\eta$ apart. Since $X$ is compact, $X$ is finite. Conversely, every action on a finite metric space is expansive and hence, $\mathcal{F}$-mean proximally expansive. 
\end{proof}

\begin{corollary}
\label{distal-finite} 
Let \(G\) be finitely generated and let \(\mathcal F=\{F_n\}\) be a F{\o}lner sequence in \(G\). If \((X,G)\) is distal, then \((X,G)\) is \(\mathcal F\)-mean proximally expansive if and only if \(X\) is finite. 
\end{corollary}

\begin{proof}
Suppose that \((X,G)\) is \(\mathcal F\)-mean proximally expansive. By Proposition \ref{Distal} above, \((X,G)\) is expansive. Then, by using \cite[Theorem 1.1]{LSXXarXiv}, we have that \(X\) is finite. The converse is easy to verify. 
\end{proof}
We now construct an example which shows that the condition of finite generation of the group is necessary in Corollary \ref{distal-finite}. 
\medskip

\begin{example} 
\label{distal-meanproximal} 
Let $A=\{0\}\cup\left\{\frac1k:k\in\mathbb N\right\}$ and let $X=A\times\{0,1\}$ be equipped 
with the metric $d((a,i),(b,j))=|a-b|+|i-j|$. Thus, \(X\) is an infinite compact metric space. Take
$G=\bigoplus_{k=1}^{\infty}\mathbb Z/2\mathbb Z$.
For \(g=(g_k)\in G\), define
\[
g\cdot(a,i)=
\begin{cases}
(a,i); & a=0\\
\Big(a,i+g_k\hspace{-0.3cm}\pmod 2\Big); & a=\frac{1}{k}.
\end{cases}
\]
Every \(g\) flips only finitely many isolated fibres, so it acts by a homeomorphism. This construction appears in \cite[Example 3.8]{LSXXarXiv} for expansivity. Clearly, the group \(G\) is not finitely generated. 

First, we show that this action is distal. Let \(x=(a,i)\) and \(y=(b,j)\) be two distinct elements in $X$. If \(a\ne b\), then \(d(gx,gy)\ge |a-b|>0\) for every \(g\in G\). If \(a=b\), then \(i\ne j\), and \(d(gx,gy)=1\) for every \(g\in G\). Thus, in either case, \(\inf_{g\in G}d(gx,gy)>0\). Hence, the action is distal.

Let us consider the F{\o}lner sequence $\mathcal{F}=\{F_n\}_{n\in\mathbb{N}}$, where
$F_n=\{g\in G:g_k=0\text{ for }k>n\}$. Then, \(|F_n|=2^n\) and for each fixed \(h\in G\), we have \(h+F_n=F_n\) for sufficiently large \(n\). 
Finally, we show that $(X,G)$ is $\mathcal F$-mean
proximally expansive. Let $x=(a,i)$ and $y=(b,j)$
be distinct points of $X$. If $a=b$, then $i\neq j$, and hence
$d(gx,gy)=1$ for every $g\in G$. Now suppose that $a\neq b$. Choose $k\in\mathbb N$
such that one of $a,b$ equals $1/k$.
For $n\geq k$, let $e_k\in F_n$ be the element
whose $k$th coordinate is $1$ and all other
coordinates are $0$. The map
$g\mapsto g+e_k$ partitions $F_n$ into pairs.
In each pair, the second coordinates of $gx$
and $gy$ agree for one element and differ
for the other, since adding $e_k$ changes
the second coordinate of exactly one of
the two points. Thus, the second coordinates
differ for exactly half the elements of $F_n$. Consequently,
\[
\frac1{|F_n|}
\sum_{g\in F_n}d(gx,gy)
=
\begin{cases}
1,&a=b,\ i\ne j,\\[2mm]
|a-b|+\dfrac12,&a\ne b.
\end{cases}
\]
It follows that
\[\quad
\inf_{x\ne y}\;
\liminf_{n\to\infty}\frac1{|F_n|}
\sum_{g\in F_n}d(gx,gy)\ge\frac12.
\]
Set \(\delta=1/4\). If \((x,y)\in R_\delta^{(X,G)}\), then \(\frac1{|F_n|}
\sum_{g\in F_n}d(gx,gy)\le1/4\) for every \(n\). The preceding estimate therefore forces \(x=y\). Hence \(R_\delta^{(X,G)}=\Delta_X\), so the action is expansive and consequently \(\mathcal F\)-mean proximally expansive.  
\end{example}

\section{Properties of Different Variants} 

\noindent For a subset $A\subseteq G$, define its upper density and lower density
with respect to the F{\o}lner sequence $\mathcal{F}=\{F_n\}_{n\in\mathbb{N}}$, respectively by 
\[
\overline{d}_{\mathcal{F}}(A)
=
\limsup_{n\to\infty}
\frac{|A\cap F_n|}{|F_n|} \mbox{ and } \underline{d}_{\mathcal{F}}(A)
=
\liminf_{n\to\infty}
\frac{|A\cap F_n|}{|F_n|}. 
\]

\begin{proposition}
The following statements hold:  
\begin{itemize}
\item [(a)] $(X,G)$ is $\mathcal{F}$-mean asymptotically expansive if and only if there exists $\delta>0$ such that, for every $(x,y)\in R_\delta^{(X,G)}$ and every $\varepsilon>0$,
\[
\overline{d}_{\mathcal{F}}
\left(
\left\{
g\in G:d(gx,gy)\geq\varepsilon
\right\}
\right)
=
0.
\] 
\item [(b)] $(X,G)$ is $\mathcal{F}$-mean proximally expansive if and only if there exists $\delta>0$ such that, for every $(x,y)\in R_\delta^{(X,G)}$ and every $\varepsilon>0$,
\[
\underline{d}_{\mathcal{F}}
\left(
\left\{
g\in G:d(gx,gy)\geq\varepsilon
\right\}
\right)
=
0.
\] 
\end{itemize}
\end{proposition} 

\begin{proof}
(a) Assume that $(X,G)$ is $\mathcal{F}$-mean asymptotically expansive. Then there exists $\delta>0$ such that for every
$(x,y)\in R_\delta^{(X,G)}$, we have 
\[
\lim_{n\to\infty}
\frac{1}{|F_n|}
\sum_{g\in F_n}d(gx,gy)
=
0.
\]
For $\varepsilon>0$, let $E_{\varepsilon}(x,y)
=
\left\{
g\in G:d(gx,gy)\geq\varepsilon
\right\}$. Since $d(gx,gy)\geq 0$ for every $g\in G$, we have for every $n\in\mathbb{N}$,

\[\sum_{g\in F_n}d(gx,gy)\geq
\sum_{g\in F_n\cap E_{\varepsilon}(x,y)}
d(gx,gy)\geq
\sum_{g\in F_n\cap E_{\varepsilon}(x,y)}\hspace{-0.1cm}
\varepsilon=\varepsilon
\left|F_n\cap E_{\varepsilon}(x,y)\right|.\]
It follows that  
\[
\varepsilon
\frac{|F_n\cap E_{\varepsilon}(x,y)|}{|F_n|}
\leq
\frac{1}{|F_n|}
\sum_{g\in F_n}d(gx,gy).
\]
Therefore,
$\varepsilon\,
\overline{d}_{\mathcal{F}}
\bigl(E_{\varepsilon}(x,y)\bigr)
=0$. 
In particular
$\overline{d}_{\mathcal{F}}
\bigl(E_{\varepsilon}(x,y)\bigr)
=
0$.
	
Conversely, suppose that there exists $\delta>0$ such that for every
$(x,y)\in R_\delta^{(X,G)}$, we have 
$\overline{d}_{\mathcal{F}}
\bigl(E_{\varepsilon}(x,y)\bigr)
=
0$ for every $\varepsilon>0$. Since $X$ is compact, $M=\operatorname{diam}(X)<\infty$. Fix $\epsilon>0$. For every $n\in\mathbb{N}$,
\begin{align*}
\frac{1}{|F_n|}
\sum_{g\in F_n}d(gx,gy)
&=
\frac{1}{|F_n|}
\sum_{\substack{g\in F_n\\ d(gx,gy)<\varepsilon}}
d(gx,gy)+
\frac{1}{|F_n|}
\sum_{\substack{g\in F_n\\ d(gx,gy)\geq\varepsilon}}
d(gx,gy)\\
&\leq
\varepsilon
+
M
\frac{|F_n\cap E_{\varepsilon}(x,y)|}{|F_n|}.
\end{align*}
It follows that 
$\limsup\limits_{n\to\infty}
\frac{1}{|F_n|}
\sum\limits_{g\in F_n}d(gx,gy)
\leq
\varepsilon$. 
Since $\varepsilon>0$ is arbitrary, we have that

\noindent $\limsup\limits_{n\to\infty}
\frac{1}{|F_n|}
\sum\limits_{g\in F_n}d(gx,gy)
=0$. Finally, it follows that 
\[\lim\limits_{n\to\infty}
\frac{1}{|F_n|}
\sum\limits_{g\in F_n}d(gx,gy)
=0.\] 
Therefore, $(X,G)$ is $\mathcal{F}$-mean asymptotically expansive.  
\medskip

\noindent (b)   Assume that $(X,G)$ is $\mathcal{F}$-mean proximally expansive. Then there exists $\delta>0$ such that, for every $(x,y)\in R_\delta^{(X,G)}$, we have 
\[\liminf\limits_{n\to\infty}\frac1{|F_n|}\sum_{g\in F_n}d(gx,gy)=0.\]
Let $\epsilon>0$. 
For each $n\in\N$, we have \[\varepsilon\frac{|\{g\in F_n:d(gx,gy)\geq\varepsilon\}|}{|F_n|}
\leq \frac1{|F_n|}\sum_{g\in F_n}d(gx,gy).\]
It follows that 
\[
\underline{d}_{\mathcal{F}}
\left(
\left\{
g\in G:d(gx,gy)\geq\varepsilon
\right\}
\right)
=
0.
\] 

Conversely, assume that there exists $\delta>0$ such that, for every $(x,y)\in R_\delta^{(X,G)}$ and every $\varepsilon>0$,
we have $\underline{d}_{\mathcal{F}}
\left(
\left\{
g\in G:d(gx,gy)\geq\varepsilon
\right\}
\right)
=
0$. Let $M=\diam(X)$. Fix $\epsilon>0$. For each $n\in\N$, we have  \[\frac1{|F_n|}\sum_{g\in F_n}d(gx,gy)
\leq \varepsilon+M \frac{|\{g\in F_n:d(gx,gy)\geq\varepsilon\}|}{|F_n|}.\]
It follows that 
\[\liminf_{n\to\infty}\frac1{|F_n|}\sum_{g\in F_n}d(gx,gy)\leq\varepsilon.\] 
Since $\epsilon>0$ is arbitrary, we have  
\[\liminf_{n\to\infty}\frac1{|F_n|}\sum_{g\in F_n}d(gx,gy)=0.\] 
Therefore $(X,G)$ is $\mathcal{F}$-mean proximally expansive.
\end{proof}

\begin{proposition}
\label{conjugacy-invariance}
Let $G$ act on the compact metric spaces $(X,d_X)$ and $(Y,d_Y)$. If $(X,G)$ and $(Y,G)$ are topologically conjugate via the topological conjugacy $\phi:X\rightarrow Y$, then 
\begin{itemize}
\item [(a)] $(X,G)$ is asymptotically expansive if and only if $(Y,G)$ is asymptotically expansive.
\item [(b)] $(X,G)$ is mean asymptotically expansive if and only if
$(Y,G)$ is mean asymptotically expansive. 
\item [(c)] $(X,G)$ is $\F$-mean proximally expansive if and only if
$(Y,G)$ is $\F$-mean proximally expansive. 
\end{itemize} 
\end{proposition} 

\begin{proof}
(a) Suppose that $(X,G)$ is
asymptotically expansive with asymptotic expansivity constant $\delta_X$. Since $\phi^{-1}:Y\to X$ is uniformly continuous, there exists $\delta_{Y}>0$ such that
$d_Y(u,v)\leq\delta_{Y}$ implies 
$d_X(\phi^{-1}(u),\phi^{-1}(v))\leq\delta_X$. 
Suppose that $v\in\Gamma_{\delta_Y}^{G}(u)$, $x=\phi^{-1}(u)$ and $y=\phi^{-1}(v)$. Then, for every $g\in G$, 
\[d_X(gx,gy)
=
d_X\bigl(\phi^{-1}(gu),\phi^{-1}(gv)\bigr)
\leq\delta_X.\]
Hence, $y\in \Gamma_{\delta_X}^G(x)$. Therefore, $(x,y)$ is asymptotic.   

Fix $\varepsilon>0$. Since $\phi:X\to Y$ is uniformly continuous, there exists $\eta>0$ such that $d_X(a,b)<\eta$ implies $d_Y(\phi(a),\phi(b))<\varepsilon$. 
Since $\{g\in G:d_X(gx,gy)\geq\eta\}$ is finite, we get that
$\{g\in G: d_Y(gu,gv)\geq\varepsilon\}$ is also finite. Thus, $(u,v)$ is asymptotic. The converse follows because $\phi:X\to Y$ is a homeomorphism. 
\smallskip 

(b) Suppose that $(X,G)$ is mean asymptotically expansive with mean asymptotic expansivity constant $\delta_X$. Since $\phi^{-1}:Y\to X$ is uniformly continuous, there exists
$\delta_Y>0$ such that $d_Y(u,v)\leq\delta_Y$ implies 
$d_X\bigl(\phi^{-1}(u),\phi^{-1}(v)\bigr)
\leq
\delta_X$. Suppose that $v\in\Gamma_{\delta_Y}^{G}(u)$. 
Set $x=\phi^{-1}(u)$ and $y=\phi^{-1}(v)$. Then, for every $g\in G$, 
\begin{align*}
d_X(gx,gy)=
d_X
\bigl(
\phi^{-1}(gu),
\phi^{-1}(gv)
\bigr)\leq
\delta_X.
\end{align*}
Hence $y\in\Gamma_{\delta_X}^{G}(x)$. 
Therefore,
$\lim\limits_{n\to\infty}
\frac{1}{|F_n|}
\sum\limits_{g\in F_n}d_X(gx,gy)
=
0$. 

Fix $\varepsilon>0$. Since $\phi$ is uniformly continuous, there is $\eta>0$ such that $d_X(a,b)<\eta$ implies 
$d_Y\bigl(\phi(a),\phi(b)\bigr)<\varepsilon$. Let $M_Y=\operatorname{diam}(Y)$
and $A_n=
\{g\in F_n:d_X(gx,gy)\geq\eta\}$. Then,
\[\frac{1}{|F_n|}
\sum_{g\in F_n}d_Y(gu,gv)
=
\frac{1}{|F_n|}
\sum_{g\in F_n}
d_Y\bigl(\phi(gx),\phi(gy)\bigr)\]
\[\leq
\varepsilon
+
M_Y\frac{|A_n|}{|F_n|}
\leq
\varepsilon
+
\frac{M_Y}{\eta}\frac{1}{|F_n|}
\sum_{g\in F_n}d_X(gx,gy)\]

 It follows that
$\limsup\limits_{n\to\infty}
\frac{1}{|F_n|}
\sum\limits_{g\in F_n}d_Y(gu,gv)
\leq
\varepsilon$. 
Since $\varepsilon>0$ is arbitrary,
\[
\lim_{n\to\infty}
\frac{1}{|F_n|}
\sum_{g\in F_n}d_Y(gu,gv)
=
0.
\]
Thus, $(Y,G)$ is mean asymptotically expansive. The converse follows because $\phi:X\to Y$ is a homeomorphism. 
\smallskip

(c) Let $\delta_X>0$ be an $\mathcal F$-mean proximal
expansive constant for $X$.
By uniform continuity of $\phi^{-1}$, choose $\delta_Y>0$ such that
\[
d_Y(u,v)\leq\delta_Y
\quad \text{ implies } \quad
d_X(\phi^{-1}(u),\phi^{-1}(v))<\delta_X.
\]
Suppose $d_Y(gu,gv)\leq\delta_Y$ for all $g\in G$. Put
$x=\phi^{-1}(u)$, $y=\phi^{-1}(v)$. Since $g\phi^{-1}(z)=\phi^{-1}(gz)$ for all $g\in G$ and $z\in Y$, we get $d_X(gx,gy)<\delta_X$ for all $g$.
Hence, there exists $n_j\to\infty$ such that
\[\lim\limits_{j\to\infty}\frac1{|F_{n_j}|}\sum_{g\in F_{n_j}}d_X(gx,gy)=0.\]

Fix $\varepsilon>0$. By uniform continuity of $\phi$, choose  $\eta>0$ such that
$d_X(a,b)<\eta$ implies $d_Y(\phi a,\phi b)<\varepsilon$.
Writing $M_Y=\diam(Y)$ and $A_n=
\{g\in F_n:d_X(gx,gy)\geq\eta\}$, we have
\begin{align*}
\frac1{|F_{n_j}|}\sum_{g\in F_{n_j}}d_Y(gu,gv)
&= \frac1{|F_{n_j}|}\sum_{g\in F_{n_j}}d_Y(g\phi(x),g\phi(y))\\
&= \frac1{|F_{n_j}|}\sum_{g\in F_{n_j}}d_Y(\phi(gx),\phi(gy))\\
&= \frac1{|F_{n_j}|}\sum_{g\in F_{n_j}\setminus A_{n_j}}d_Y(\phi(gx),\phi(gy))+\frac1{|F_{n_j}|}\sum_{g\in A_{n_j}}d_Y(\phi(gx),\phi(gy))\\
&\leq\varepsilon+\frac{M_Y}{\eta}\frac1{|F_{n_j}|}\sum_{g\in F_{n_j}}d_X(gx,gy).    
\end{align*}
It follows that $\liminf\limits_{j\to\infty}\frac1{|F_{n_j}|}\sum\limits_{g\in F_{n_j}}d_Y(gu,gv)\leq\varepsilon$. Since $\varepsilon>0$ is arbitrary, 
\[\liminf\limits_{j\to\infty}\frac1{|F_{n_j}|}\sum\limits_{g\in F_{n_j}}d_Y(gu,gv)=0.\]
Thus, $Y$ is $\mathcal F$-mean proximally expansive. The converse follows because $\phi:X\to Y$ is a homeomorphism.  
\end{proof}

\begin{corollary}
\label{metric-independence} 
The following statements hold for $(X,G)$:
\begin{itemize}
\item [(a)] Asymptotic expansivity does not depend on the choice of a compatible metric on the compact metrizable space.
\item [(b)] Mean asymptotic expansivity does not depend on the choice of a compatible metric on the compact metrizable space. 
\item [(c)] $\mathcal{F}$-mean proximal expansivity does not depend on the choice of a compatible metric on the compact metrizable space. 
\end{itemize} 
\end{corollary}

\begin{proof}
Let $d_1$ and $d_2$ be compatible metrics on the compact metrizable space $X$. The identity map $\operatorname{id}_X:(X,d_1)\rightarrow(X,d_2)$ 
is a topological conjugacy between the corresponding actions. Then, the conclusions (a), (b) and (c) respectively follow from (a), (b) and (c) of
Proposition~\ref{conjugacy-invariance}.  
\end{proof} 

Let $G$ act continuously on each of the compact metric spaces $(X_1,d_1),\ldots,(X_m,d_m)$. The diagonal action of $G$ on $\prod\limits_{i=1}^{m}X_i$ is defined as 
\[G\times \prod_{i=1}^{m}X_i\to \prod_{i=1}^{m}X_i\] 
\[g(x_1,x_2,\ldots,x_m)=(gx_1,gx_2,\ldots,gx_m)\] 
Further, equip $\prod\limits_{i=1}^{m}X_i$ with the maximum metric
\[d_{\infty}\bigl((x_1,\ldots,x_m),(y_1,\ldots,y_m)\bigr)
=
\max\{d_i(x_i,y_i):1\leq i\leq m\}.\] 

\begin{proposition}
\label{finite-products}
Let $G$ act continuously on $(X_1,d_1),(X_2,d_2),\cdots,(X_m,d_m)$ and let $G$ act diagonally on $(X,d_{\infty})$, where $X=\prod\limits_{i=1}^{m}X_i$. Then,  
\begin{itemize}
\item [(a)] $(X,G)$ is asymptotically expansive if and only if $(X_i,G)$ is asymptotically expansive for every \(i=1,\ldots,m\).
\item [(b)] $(X,G)$ is mean asymptotically expansive if and only if $(X_i,G)$ is mean asymptotically expansive for every \(i=1,\ldots,m\).  
\end{itemize} 
\end{proposition}

\begin{proof}
(a) Suppose first that each factor has an asymptotic expansivity constant
$\delta_i>0$, and put $\delta=\min_{1\leq i\leq m}\delta_i$.  If $(x,y)\in R_\delta^{(X,G)}$,
then $(x_i,y_i)\in R_{\delta_i}^{(X_i,G)}$ for every $i$.  For
$\varepsilon>0$, each set
$B_i=\{g\in G:d_i(gx_i,gy_i)\geq\varepsilon\}$
is finite.  Since
$\{g\in G:d(gx,gy)\geq\varepsilon\}=\bigcup_{i=1}^m B_i$, 
 $(x,y)$ is asymptotic.
\smallskip 

Conversely, suppose that the product is asymptotically expansive with constant
$\delta>0$.  Fix $i$, and choose a point $z_j\in X_j$ for each $j\neq i$.
If $(x_i,y_i)\in R_\delta^{(X_i,G)}$, insert $x_i$ and $y_i$ into the $i$th
coordinate and use $z_j$ in every other coordinate.  The resulting product pair belongs to $R_\delta^{(X,G)}$, and its product distance at every group
element equals $d_i(gx_i,gy_i)$.  Hence $(x_i,y_i)$ is asymptotic.
\smallskip 

\noindent (b) Suppose that every factor $(X_i,G)$ is mean asymptotically
expansive. For each $i\in\{1,\ldots,m\}$, choose a mean asymptotic
expansivity constant $\delta_i>0$. 
Set $\delta=\min_{1\leq i\leq m}\delta_i$. 
Suppose that
$x=(x_1,\ldots,x_m)$
and $y=(y_1,\ldots,y_m)$
satisfy $d(gx,gy)\leq\delta$
for every $g\in G$. Then, for each $i\in\{1,\ldots,m\}$,
$d_i(gx_i,gy_i)
\leq
\delta
\leq
\delta_i$
for every $g\in G$. Consequently, for each $i\in\{1,\ldots,m\}$, we have
\[
\lim_{n\to\infty}
\frac{1}{|F_n|}
\sum_{g\in F_n}d_i(gx_i,gy_i)
=
0.
\] 
Now,
\[\frac{1}{|F_n|}
\sum\limits_{g\in F_n}d(gx,gy)
=
\frac{1}{|F_n|}
\sum\limits_{g\in F_n}
\max_{1\leq i\leq m}d_i(gx_i,gy_i)
\leq
\sum\limits_{i=1}^{m}
\frac{1}{|F_n|}
\sum_{g\in F_n}d_i(gx_i,gy_i).\] 

\noindent It follows that 
\[
\lim_{n\to\infty}
\frac{1}{|F_n|}
\sum_{g\in F_n}d(gx,gy)
=
0.
\]
Therefore, $(X,G)$ is mean asymptotically expansive.
\smallskip	

Conversely, suppose that $(X,G)$ is mean asymptotically expansive
with mean asymptotic expansivity constant $\delta$. Fix $i\in\{1,\ldots,m\}$.
For each $j\neq i$, choose arbitrary points
$z_j\in X_j$. Suppose that $x_i,y_i\in X_i$
satisfy $d_i(gx_i,gy_i)\leq\delta$
for all $g\in G$. Define
$x
=
(z_1,\ldots,z_{i-1},x_i,z_{i+1},\ldots,z_m)$
and
$y
=
(z_1,\ldots,z_{i-1},y_i,z_{i+1},\ldots,z_m)$. 

Now, for each $g\in G$, 
$d(gx,gy)=d_i(gx_i,gy_i)\leq\delta$ and
hence, 
\[
\lim_{n\to\infty}
\frac{1}{|F_n|}
\sum_{g\in F_n}d(gx,gy)
=
0.
\]	
Since $d(gx,gy)=d_i(gx_i,gy_i)$, 
we obtain
\[
\lim_{n\to\infty}
\frac{1}{|F_n|}
\sum_{g\in F_n}d_i(gx_i,gy_i)
=
0.
\]
Therefore, $(X_i,G)$ is mean asymptotically expansive. 
\end{proof} 

\begin{proposition}
\label{Product}
Let $G$ act continuously on $(X,d_X)$ and $(Y,d_Y)$ and let $G$ act diagonally on $(X\times Y,d_{\infty})$. Then the following hold:  
\begin{itemize}
\item [(a)] If $(X,G)$ is $\mathcal F$-mean proximally expansive and $(Y,G)$ is mean asymptotically expansive, then $(X\times Y,G)$
is $\mathcal F$-mean proximally expansive.   
\item[(b)] If $(X\times Y,G)$ is $\mathcal F$-mean proximally expansive, then
both $(X,G)$ and $(Y,G)$ are so. 
\item[(c)] If $\mathcal F$ is tempered, then $(X\times Y,G)$ is
$\mathcal F$-mean proximally expansive if and only if both $(X,G)$ and $(Y,G)$ are so. 
\end{itemize} 
\end{proposition}

\begin{proof}
(a) Let $\delta_X$ and $\delta_Y>0$ be the $\mathcal{F}$-mean proximally expansive constant of $(X,G)$ and mean asymptotic expansivity constant for $(Y,G)$, respectively and let $\delta=\min\{\delta_X,\delta_Y\}$. Now, suppose that $d_{\infty}((gx_1,gy_1),(gx_2,gy_2))\leq \delta$ for all $g\in G$. Then, $(x_1,x_2)\in R_{\delta_X}^{(X,G)}$ and
$(y_1,y_2)\in R_{\delta_Y}^{(Y,G)}$. 

\noindent By $\mathcal{F}$-mean proximal expansivity of $(X,G)$, there exists
$n_j\to\infty$ such that 
\[\lim\limits_{j\to\infty}\frac1{|F_{n_j}|}\sum_{g\in F_{n_j}}d_X(gx_1,gx_2)=0.\] 
Further, by mean asymptotic expansivity of $(Y,G)$, we have
\[\lim\limits_{n\to\infty}\frac1{|F_{n}|}\sum_{g\in F_{n}}d_Y(gy_1,gy_2)=0.\]
Now, the product averages converge to zero along $(n_j)$ because of the following inequality 
\[
\frac1{|F_{n_j}|}\sum_{g\in F_{n_j}}d_\infty\bigl((gx_1,gy_1),(gx_2,gy_2)\bigr)
\leq
\frac1{|F_{n_j}|}\sum_{g\in F_{n_j}}d_X(gx_1,gx_2)+\frac1{|F_{n_j}|}\sum_{g\in F_{n_j}}d_Y(gy_1,gy_2).\]
(b) Fix any $y_0\in Y$ and consider the pairs
$(x_1,y_0)$ and $(x_2,y_0)$.
Then, the distance $d_{\infty}((gx_1,gy_0),(gx_2,gy_0))$ is equal to $d_X(gx_1,gx_2)$, 
so a mean proximally expansive constant for $(X\times Y,G)$ is also a mean proximally expansive constant for $(X,G)$. The argument for $Y$ is identical. 
\smallskip 

\noindent (c) By Theorem \ref{Tempered-MPE-iff-MAE}, each mean
proximally expansive factor is mean asymptotically expansive. Then, Part (a) and Part (b) prove that (c) holds. 
\end{proof} 

\begin{remark}
One can extend Proposition \ref{Product} to a finite product of compact metric spaces. 
\end{remark}
\medskip

\begin{proposition}
\label{Subsystems}
Let $(X,G)$ be a group action and let $Y\subseteq X$ be a nonempty closed $G$-invariant subset. 
\begin{itemize}
\item [(a)] If $(X,G)$ is asymptotically expansive, then $(Y,G)$ is asymptotically
expansive.
\item [(b)] If $(X,G)$ is mean asymptotically expansive, then $(Y,G)$ is mean asymptotically
expansive. 
\item [(c)] If $(X,G)$ is $\F$-mean proximally expansive, then $(Y,G)$ is $\F$-mean proximally expansive. 
\end{itemize} 
\end{proposition}

\begin{proof}
We prove only (b). A similar argument can be applied to prove (a) and (c). 

\noindent (b) Let $\delta>0$ be a mean asymptotic expansivity constant for $(X,G)$. Suppose that $x,y\in Y$ satisfy
$d(gx,gy)\leq\delta$
for every $g\in G$. Then
$y\in\Gamma_{\delta}^{G}(x)$
when $x$ and $y$ are considered as points of $X$.
Since $(X,G)$ is mean asymptotically expansive,
\[
\lim_{n\to\infty}
\frac{1}{|F_n|}
\sum_{g\in F_n}d(gx,gy)
=
0.
\] 
Thus, $(Y,G)$ is mean asymptotically
expansive with the mean asymptotic expansivity constant $\delta$. 
\end{proof}

\begin{proposition}
\label{finite-index}
Let $H$ be a subgroup of $G$ such that $[G:H]$ is finite. Then, 
\begin{itemize}
\item [(a)] $(X,G)$ is asymptotically expansive if
and only if $(X,H)$ is asymptotically expansive. 
\item [(b)] $(X,G)$ is mean asymptotically expansive if
and only if $(X,H)$ is mean asymptotically expansive.  
\end{itemize}
\end{proposition} 

\begin{proof}
(a) Choose representatives $r_1,\dots,r_k$ for the left cosets of $H$, so that $G=\bigsqcup_{i=1}^k r_iH$. 
Suppose first that $(X,G)$ is asymptotically expansive with constant
$\delta>0$.  Since the maps $r_i:X\to X$ are uniformly
continuous, there exists $\eta>0$ such that
$d(u,v)\leq\eta$ implies that 
$d(r_iu,r_iv)\leq\delta$
for every $i$.  If $(x,y)\in R_\eta^{(X,H)}$, write $g=r_ih$.  Then
$d(gx,gy)=d(r_ihx,r_ihy)\leq\delta$. 
Thus $(x,y)\in R_\delta^{(X,G)}$, so it is asymptotic pair with respect to $G$-action and therefore asymptotic pair with respect to $H$-action.
\smallskip

Conversely, suppose that $(X,H)$ is asymptotically expansive with constant
$\delta>0$.  If $(x,y)\in R_\delta^{(X,G)}$, then $(x,y)\in R_\delta^{(X,H)}$.  Fix
$\varepsilon>0$.  For each $i$, choose $\rho_i>0$ such that
$d(u,v)<\rho_i$ implies 
$d(r_iu,r_iv)<\varepsilon$. 
Since $(x,y)$ is asymptotic pair with respect to $H$-action, the set
$K_i=\{h\in H:d(hx,hy)\geq\rho_i\}$
is finite.  If $g=r_ih\notin\bigcup_i r_iK_i$, then $h\notin K_i$, and hence
$d(gx,gy)<\varepsilon$.  The union $\bigcup_i r_iK_i$ is finite, so
$(x,y)$ is asymptotic pair with respect to $G$-action. 
\smallskip

(b) Suppose that $(X,H)$ is mean asymptotically expansive with mean asymptotically expansive
constant $\delta$. Define
\[R_{\delta}^{(X,G)}
=
\left\{
(x,y)\in X\times X:
d(gx,gy)\leq\delta
\text{ for all }g\in G
\right\}\]
and
\[R_{\delta}^{(X,H)}
=
\left\{
(x,y)\in X\times X:
d(hx,hy)\leq\delta
\text{ for all }h\in H
\right\}.\] 
Since $H\subseteq G$, 
we have $R_{\delta}^{(X,G)}\subseteq R_{\delta}^{(X,H)}$. 
Let $\nu$ be a $G$-invariant Borel probability measure on
$R_{\delta}^{(X,G)}$. Then $\nu$ is also $H$-invariant and, since
$R_{\delta}^{(X,G)}\subseteq R_{\delta}^{(X,H)}$, 
it may be regarded as an $H$-invariant Borel probability measure on $R_{\delta}^{(X,H)}$. By Proposition~\ref{invariant-measure},
$\nu(\Delta_X)=1$. Applying  Proposition~\ref{invariant-measure} again to the $G$-action shows that $(X,G)$ is mean asymptotically expansive. 
	
Conversely, suppose that $(X,G)$ is mean asymptotically expansive with mean asymptotic expansivity constant $\delta$. 
Choose representatives
\[r_1=e,r_2,\ldots,r_k
\text{ for the left cosets of $H$ in $G$, so that }
G
=
\bigcup_{i=1}^{k}r_iH.\] 
Since each map
$r_i:X\rightarrow X$
is uniformly continuous, there exists $\eta>0$ such that
$d(u,v)\leq\eta$ implies 
$d(r_iu,r_iv)\leq\delta$
for every $i\in\{1,\ldots,k\}$. 
Suppose that $(x,y)\in R_{\eta}^{(X,H)}$. 
For any $g\in G$, write $g=r_ih$
for some $i\in\{1,\ldots,k\}$ and some $h\in H$.
Since $d(hx,hy)\leq\eta$, 
we obtain $d(gx,gy)
=
d(r_ihx,r_ihy)
\leq
\delta$. Thus
$R_{\eta}^{(X,H)}\subseteq R_{\delta}^{(X,G)}$. Now let $\nu$ be an $H$-invariant Borel probability measure on
$R_{\eta}^{(X,H)}$. Define
$\overline{\nu}
=
\frac{1}{k}
\sum\limits_{i=1}^{k}(r_i)_{*}\nu$. 
Since $R_{\eta}^{(X,H)}\subseteq R_{\delta}^{(X,G)}$
and $R_{\delta}^{(X,G)}$ is $G$-invariant, we have 
$\overline{\nu}(R_{\delta}^{(X,G)})=1$.

We claim that $\overline{\nu}$ is $G$-invariant.
Fix $g\in G$. For each $i$, there exist a unique
$j=j(i)\in\{1,\ldots,k\}$
and some $h_i\in H$
such that $gr_i=r_{j(i)}h_i$. 
Because $\nu$ is $H$-invariant,
$g_{*}(r_i)_{*}\nu
=
(r_{j(i)})_{*}(h_i)_{*}\nu
=
(r_{j(i)})_{*}\nu$.
Since
$i\mapsto j(i)$ is a permutation of
$\{1,\ldots,k\}$, 
we conclude that
$g_{*}\overline{\nu}
=
\overline{\nu}$.
Hence $\overline{\nu}$ is $G$-invariant.
By
Proposition~\ref{invariant-measure}, we get 
$\overline{\nu}(\Delta_X)=1$. 
Since every $r_i$ preserves $\Delta_X$,
$(r_i)_{*}\nu(\Delta_X)
=
\nu(\Delta_X)$. 
Therefore,
\[1
=
\overline{\nu}(\Delta_X)
=
\frac{1}{k}
\sum_{i=1}^{k}\nu(\Delta_X)
=
\nu(\Delta_X).\]  
Thus, every $H$-invariant Borel probability measure on $R_{\eta}^{(X,H)}$ is
supported on $\Delta_X$. 
Applying
Proposition~\ref{invariant-measure} to the
$H$-action, we conclude that $(X,H)$ is mean asymptotically
expansive.  
\end{proof} 

\begin{proposition}
\label{Prox-finite-index}
Let $H$ be a subgroup of $G$ such that $[G:H]$ is finite. Let
$\F=\{F_n\}_{n\in\mathbb{N}}$ be a F{\o}lner sequence in $G$, and set
$E_n=F_n\cap H$. Then, there exists $N\in \mathbb{N}$ such that
$\E=\{E_n\}_{n\geq N}$ is a F{\o}lner sequence in $H$.  Moreover,
$(X,G)$ is $\F$-mean proximally expansive if and only if $(X,H)$ is $\E$-mean proximally expansive.  
\end{proposition} 

\begin{proof}
Put $q=[G:H]$, and choose left coset representatives
$t_1=e,t_2,\ldots,t_q$ such that
$G=\bigsqcup_{i=1}^{q}t_iH$. 
Define $\widehat F_n=\bigsqcup_{i=1}^{q}t_iE_n$ where $E_n=F_n\cap H$. 
Since $t_iE_n=t_iF_n\cap t_iH$, 
\begin{align*}
\left|\frac{|\widehat F_n|}{|F_n|}-1\right|
\leq\frac{|F_n\triangle\widehat F_n|}{|F_n|}&=\frac1{|F_n|}\sum_{i=1}^{q}
\bigl|(F_n\cap t_iH)\triangle(\widehat F_n\cap t_iH)\bigr|\notag\\
&=\frac1{|F_n|}\sum_{i=1}^{q}
\bigl|(F_n\cap t_iH)\triangle(t_iF_n\cap t_iH)\bigr|\notag\\
&=\frac1{|F_n|}\sum_{i=1}^{q}
\bigl|(F_n\triangle t_iF_n)\cap t_iH\bigr|\notag\le\sum_{i=1}^{q}
\frac{|F_n\triangle t_iF_n|}{|F_n|}
\rightarrow 0.
\label{eq:coset-approximation}
\end{align*}
As $|\widehat F_n|=q|E_n|$, it follows that
\begin{equation}\label{eq:subgroup-density}
\frac{|E_n|}{|F_n|}\rightarrow\frac1q.
\end{equation}
In particular, there exists $N\in\N$ such that $E_n$ is nonempty for all $n\geq N$.
For $h\in H$, we have $hE_n=hF_n\cap H$, and therefore
\[
\frac{|hE_n\triangle E_n|}{|E_n|}
\le
\frac{|F_n|}{|E_n|}
\frac{|hF_n\triangle F_n|}{|F_n|}
\rightarrow0.
\]
Thus, 
$\E=\{E_n\}_{n\geq N}$ is a F{\o}lner sequence in $H$. Let $M=\diam(X)$. Then, for all $n\geq N$ and $x,y\in X$, we have 
\[
\Big|\frac1{|F_n|}\sum_{g\in F_n}d(gx,gy)-\frac1{|\widehat F_n|}\sum_{h\in \widehat F_n}d(hx,hy)\Big|
\le 2M\frac{|F_n\triangle \widehat F_n|}{|F_n|}.
\]  
\begin{equation}\label{eq:average-approximation}
\text{Hence, } \sup_{x,y\in X}
\Big|\frac1{|F_n|}\sum_{g\in F_n}d(gx,gy)-\frac1{|\widehat F_n|}\sum_{h\in \widehat F_n}d(hx,hy)\Big|\rightarrow0.
\end{equation}
Introduce the metric
$\rho(x,y)=\max_{1\le i\le q}d(t_ix,t_iy)$. 
Since $t_1=e$ and the finitely many maps $x\mapsto t_ix$ are continuous,
$\rho$ is a compatible metric on $X$, with $d\le\rho\le M$.
For every $x\in X$ and $\delta>0$, we have
\begin{align}
\Gamma_\delta^{H,\rho}(x)
&=\{y\in X:d(t_ihx,t_ihy)\le\delta
\text{ for every }i\text{ and }h\in H\}\notag=\Gamma_\delta^{G,d}(x).
\label{eq:bowen-identity}
\end{align}
Furthermore, 
\[
D_{\widehat F_n}^d(x,y)
=\frac1{q|E_n|}
\sum_{h\in E_n}\sum_{i=1}^{q}d(t_ihx,t_ihy),
\]
whereas
\[
D_{E_n}^{\rho}(x,y)
=\frac1{|E_n|}
\sum_{h\in E_n}\max_{1\le i\le q}d(t_ihx,t_ihy).
\]
It follows that 
\begin{equation}\label{eq:average-comparison}
D_{\widehat F_n}^d(x,y)
\le D_{E_n}^{\rho}(x,y)
\le qD_{\widehat F_n}^d(x,y).
\end{equation}
Consequently, by \eqref{eq:average-approximation} and
\eqref{eq:average-comparison}, every pair $x,y\in X$ satisfies
\begin{equation*}
\liminf_{n\to\infty}D_{F_n}^d(x,y)=0 \text{ if and only if }
\liminf_{n\to\infty}D_{E_n}^{\rho}(x,y)=0.
\end{equation*} 
This implies that
$(X,G,d)$ is $\F$-mean proximally expansive if and only if
$(X,H,\rho)$ is $\E$-mean proximally expansive. By Corollary \ref{metric-independence} (c),
$(X,H,\rho)$ is $\E$-mean proximally expansive if and only if $(X,H,d)$ is $\E$-mean proximally expansive.  
\end{proof}

We now give an example to show that the finite-index assumption cannot be removed from Proposition \ref{finite-index} and Proposition \ref{Prox-finite-index}.  
\medskip

\begin{example}
\label{AE-NA}
Let $\mathbb{Z}^{2}$
act on $X=\{0,1\}^{\mathbb{Z}}$
by $(m,n)\bx=\sigma^{m}(\bx)$, 
where $\sigma:X\to X$ is the shift homeomorphism given by 
\[\sigma(\cdots,x_{-3},x_{-2},x_{-1},\dot{x_0},x_1,x_2,x_3,\cdots)=(\cdots,x_{-2},x_{-1},x_0,\dot{x_1},x_2,x_3,x_4,\cdots)\] 
Since $\sigma$ is expansive, the $\mathbb{Z}^2$-action is
expansive and hence, it is asymptotically expansive. Further, it is mean asymptotically expansive and mean proximally expansive along every F{\o}lner sequence of $\mathbb{Z}^2$. Its restriction to \(H=\{0\}\times\Z\) is the identity action. For every \(\delta>0\), the shift space contains distinct points at distance less than \(\delta\) and their distance under the identity action remains a positive constant. Thus, the restricted action has none of the three properties under discussion. Therefore, we conclude that these properties are not inherited by action of infinite-index subgroups, in general. Furthermore since $\bf 0$ and $\bf 1$ are fixed point, $(\bf{0},\bf{1})$ is not an asymptotic pair. So, the given system is not asymptotic.
\end{example}







\end{document}